\documentclass[10pt]{amsart}
\usepackage{amsmath,amssymb,amsthm,mathtools}
\usepackage[left=2.5cm,right=2.5cm,top=2.5cm,bottom=2.5cm]{geometry}
\usepackage{enumitem,cite}
\usepackage{xcolor,graphicx}
\usepackage{verbatim}
\usepackage{hyperref}
\usepackage{soul}
\hypersetup{colorlinks=true,linkcolor=blue,citecolor=blue,filecolor=blue,urlcolor=blue,
pdftitle={New solutions of the Brezis--Nirenberg problem in dimension three},
pdfauthor={Antonio J. Fern\'andez, Mar\'ia Medina, S\'ergio L. N. Neves, Angela Pistoia}}
\allowdisplaybreaks[2]
\renewcommand{\leq}{\leqslant}
\renewcommand{\geq}{\geqslant}

\setlist[enumerate]{label=\textup{(\roman*)},leftmargin=*}
\numberwithin{equation}{section}
\newtheorem{theorem}{Theorem}[section]
\newtheorem{proposition}[theorem]{Proposition}
\newtheorem{lemma}[theorem]{Lemma}

\theoremstyle{definition}
\newtheorem{remark}[theorem]{Remark}
\newcommand{\R}{\mathbb R}
\newcommand{\eps}{\varepsilon}
\newcommand{\B}{\mathbf{B}}
\renewcommand{\epsilon}{\varepsilon}

\title[New solutions of the Brezis--Nirenberg problem]{New solutions of the Brezis--Nirenberg problem\\ in dimension three}

\author[A. J. Fern\'andez]{Antonio J.\ Fern\'andez}
\address{
\newline
{\upshape\bfseries\small Antonio J. Fern\'andez}\nopagebreak
\vspace{0.1cm}
\newline \indent Departamento de Matem\'aticas, Universidad Aut\'onoma de Madrid, Madrid, Spain}
\email{antonioj.fernandez@uam.es}

\author[M. Medina]{Mar\'ia Medina}
\address{\vspace{-0.5cm}
\newline
{\upshape\bfseries\small Mar\'ia Medina}
\vspace{0.1cm}
\newline \indent Departamento de Matem\'aticas, Universidad Aut\'onoma de Madrid, Madrid, Spain}
\email{maria.medina@uam.es}

\author[S. L. N. Neves]{S\'ergio L. N.\ Neves}
\address{\vspace{-0.5cm}
\newline
{\upshape\bfseries\small S\'ergio L. N. Neves}
\vspace{0.1cm}
\newline \indent Universidade Estadual Paulista (UNESP), Instituto
de Bioci\^encias, Letras e Ci\^encias Exatas, \newline \indent S\~ao Jos\'e
do Rio Preto, Brazil }
\email{sergio.neves@unesp.br}

\author[A. Pistoia]{Angela Pistoia}
\address{\vspace{-0.5cm}
\newline
{\upshape\bfseries\small Angela Pistoia}\nopagebreak
\vspace{0.1cm}
\newline \indent Dipartimento di Scienze di Base e Applicate per l'Ingegneria, Sapienza Universit\`a di Roma, Rome, Italy}
\email{angela.pistoia@uniroma1.it}

\begin{document}
\begin{abstract} We give a simple construction of sign-changing solutions of the Brezis--Nirenberg problem in the three-dimensional unit ball, for every sufficiently small positive parameter. Our construction, based on a Lyapunov--Schmidt reduction, uses as a building block a low energy sign-changing solution of the Yamabe equation. A key step is to prove its nondegeneracy, modulo dilations, in a suitable symmetry class. As the positive parameter tends to zero, both the positive and negative parts of the constructed solutions concentrate at the origin.
% We construct sign-changing solutions of the Brezis--Nirenberg problem in the three-dimensional unit ball for every sufficiently small positive parameter. Both signs concentrate at the origin, although each solution vanishes there and along two diameters. The rescaled solutions converge to the stereographic image of a balanced spherical solution whose nodal set is the Clifford torus. We choose the pole on this torus and prove that dilation spans the kernel in the prescribed symmetry class. This leaves a single scale to determine. We compute its limiting ratio to the parameter from the $L^2(\R^3)$ norm of the entire solution and the coefficient of its dipole at infinity.
\end{abstract}
\maketitle

\section{Introduction}\label{sec:intro}
 
Let $\Omega \subset \R^n$, $n \geq 3$, be a bounded domain with smooth boundary $\partial \Omega$. In 1983, motivated by its resemblance with some variational problems in geometry and physics, Brezis and Nirenberg \cite{BN}  studied the problem
\begin{equation}\tag{BNP}\label{BNP}
\left\{
\begin{aligned}
-\Delta u & =\varepsilon u+u^{\frac{n+2}{n-2}}, \quad u > 0 && \text{in } \Omega,\\
u& =0 && \text{on } \partial\Omega.
\end{aligned}
\right.
\end{equation}
If $\Omega$ is starshaped, Pohozaev's identity \cite{Pohozaev} implies that \eqref{BNP} with $\varepsilon = 0$ has no solution. In \cite{BN} the authors analyze whether adding the lower order perturbation can restore solvability of \eqref{BNP} for every domain $\Omega$. As they explicitly point out in \cite{BN}, \emph{surprisingly, the cases where $n = 3$ and $n \geq 4$ turn out to be quite different:}
\begin{itemize}
\item[$(a)$] \emph{when $n \geq 4$, problem \eqref{BNP} has a solution for every $\epsilon \in (0, \lambda_1)$, where $\lambda_1$ denotes the first eigenvalue of $-\Delta$; moreover it has no solution if $\epsilon \not \in (0,\lambda_1)$ and $\Omega$ is starshaped;}
\item[$(b)$] \emph{when $n = 3$, \eqref{BNP} is much more delicate and we have a complete solution only when $\Omega$ is a ball. In that case, problem \eqref{BNP} has a solution if and only if $\epsilon \in (\lambda_1/4,\lambda_1)$.}
\end{itemize}
Since this seminal paper, the case where $n = 3$, $\Omega = \mathbf{B} := B_1(0)$ and $\epsilon \in (0,\lambda_1/4]$ has been of paramount significance. In Brezis' influential review paper \cite{Brezis}, where his favorite open problems are gathered, he explicitly asks about the existence of nontrivial sign-changing solutions of  
\begin{equation*}\tag{BN}\label{eq:BN}
 \left\{\begin{aligned}
   -\Delta u&=\eps u+u^5 &&\text{in }\B,\\
   u&=0 &&\text{on }\partial\B,
 \end{aligned}\right. 
\end{equation*}
in the case where $\epsilon \in (0,\lambda_1/4]$. This question, already implicit in \cite{BN}, has been recently considered by Sun, Wei and Yang in \cite{SWYfull}. In this preprint they prove the existence of infinitely many sign-changing solutions of \eqref{eq:BN} for every $\eps>0$. We refer as well to their companion paper \cite{SWYsmall}, where they address the case of sufficiently small $\epsilon > 0$ and provide a simplified proof, relying however on some of the results in \cite{SWYfull}. We will provide more details on \cite{SWYsmall, SWYfull} in Subsection~\ref{sec:related-literature}.

In this paper we construct a new family of sign-changing solutions of \eqref{eq:BN} for all sufficiently small $\eps>0$. Our construction relies on a suitable sign-changing solution $W \in H^1(\R^3) \cap C^{\infty}(\R^3)$ of the Yamabe equation
\begin{equation}\label{eq:Yamabe}
 -\Delta W=W^5\quad\text{in }\R^3,
\end{equation}
that we construct and analyze in Section~\ref{sec:entire}. Its asymptotic behavior at infinity determines a vector $D\ne0$, and its $L^2(\R^3)$ norm a constant $d_* \in (0,\infty)$. More precisely, 
\begin{equation}\label{eq:intro-d}
 W(y)=\frac{D\cdot y}{|y|^3}+O(|y|^{-3})\quad\text{as }|y|\to\infty,\qquad
 M:=\int_{\R^3} W^2\,dy,\qquad d_*:=\frac{M}{6\pi|D|^2}.
\end{equation}
Having this solution of \eqref{eq:Yamabe} at hand, our main result reads as follows:

%Likewise, we denote by $\widetilde v$ the extension of $v$ by zero off $\B$, write $v^\pm=\max\{\pm v,0\}$, and use the Dirichlet norm
%$\|v\|_{\dot{H}^1(\R^3)}=(\int_{\R^3}|\nabla v|^2\,dx)^{1/2}$.
%This is precisely the problem we are interested in. Note that, as pointed out in \cite{Brezis}, this question had been implicitly raised in \cite{BN}.

\begin{theorem} \label{thm:main}
There exist $\varepsilon_0>0$ and $C>0$ such that, for every $\varepsilon\in(0,\varepsilon_0)$, problem \eqref{eq:BN} admits a sign-changing solution $u_\varepsilon\in C^\infty(\overline{\mathbf B})$ satisfying
\begin{equation}\label{eq:intro-sym}
u_\varepsilon(-x_1,x_2,x_3)=u_\varepsilon(x_1,-x_2,x_3)=u_\varepsilon(x),
\quad
u_\varepsilon(x_2,x_1,-x_3)=-u_\varepsilon(x), \quad \textup{\textit{for all} } x \in \mathbf{B}.
\end{equation}
Moreover:
\begin{itemize}
\item[$(i)$]  There exists $\delta_\varepsilon>0$ such that
\[
\left|\frac{\delta_\varepsilon}{\varepsilon}-d_*\right|\leq C\sqrt{\varepsilon},
\qquad
\left\|\delta_\varepsilon^{1/2}\widetilde{u}_\varepsilon(\delta_\varepsilon\,\cdot)-W\right\|_{\dot H^1(\mathbb R^3)}
\leq C\varepsilon^{3/2},
\]
where $\widetilde{u}_\varepsilon$ denotes the zero extension of $u_\varepsilon$ to $\mathbb R^3$. \smallbreak
\item[$(ii)$] Its interior nodal set contains the two orthogonal diameters
\[
\left\{(s,s,0): |s|<\tfrac{1}{\sqrt2}\right\}
\cup
\left\{(s,-s,0): |s|<\tfrac{1}{\sqrt2}\right\}.
\]
\item[$(iii)$] For all $\zeta \in C(\overline{\mathbf B})$, 
\[
\lim_{\varepsilon\downarrow0}\int_{\mathbf B}\zeta(x)\bigl(u_\varepsilon^\pm(x)\bigr)^6\,dx
=\frac{\zeta(0)}{2}\int_{\mathbb R^3}|W(y)|^6\,dy, 
\]
where \(u_\varepsilon^\pm:=\max\{\pm u_\varepsilon,0\}\).
\end{itemize}
\end{theorem}

\begin{figure}[h]
\includegraphics[scale=1.2]{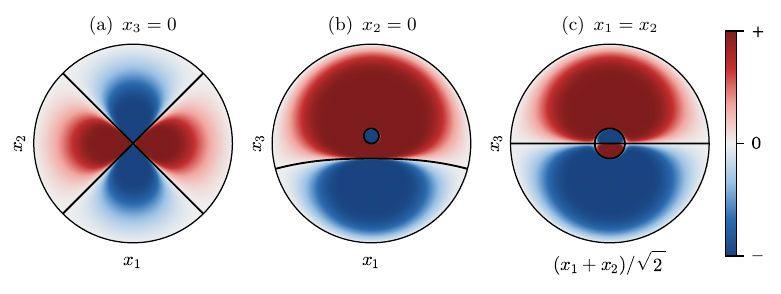}
\caption{Sections of the leading approximation of
$u_\varepsilon$ in $\mathbf B$, for $\delta=0.15$, on the planes
(a) $x_3=0$, (b) $x_2=0$, and (c) $x_1=x_2$.
Red and blue indicate positive and negative values, respectively,
and the black curves mark the nodal set.}
\label{f1}
\end{figure}

Figure \ref{f1} shows three planar sections of the leading approximation of the solutions constructed above. In particular, panel (a) displays the two orthogonal nodal diameters described in part $(ii)$ of the theorem.

\subsection{Sketch of the proof} We first explain the choice of $W$. We start from a smooth sign-changing $O(2)\times O(2)$-invariant solution of the Yamabe equation in $\mathbb{S}^3$ constructed by Fern\'andez and Petean \cite{FP}, and stress that its nodal set is the Clifford torus $\mathbb{S}^1 (1/\sqrt{2}) \times \mathbb{S}^1 (1/\sqrt{2})$. We then define $W$ by composing this spherical solution with the inverse stereographic projection and multiplying by the conformal factor $(2/(1+|x|^2))^{1/2}$. We choose a regular point of the nodal Clifford torus as the projection pole so that $W \in L^2(\R^3)$. Indeed, the vanishing of the spherical solution at the pole improves the decay at infinity of $W$ from $|x|^{-1}$ to $|x|^{-2}$, so $W\in L^2(\R^3)$. Since the zero is regular, a first-order Taylor expansion gives the asymptotic behavior in \eqref{eq:intro-d} with $D\ne0$. We also choose the projection pole and the Euclidean coordinates so that $W$ satisfies the symmetries in Theorem \ref{thm:main}. This key choice, described explicitly in Section~\ref{sec:entire}, allows us to carry out the Lyapunov--Schmidt reduction within the same symmetry class.

\begin{figure}[h]
\includegraphics[scale=0.8]{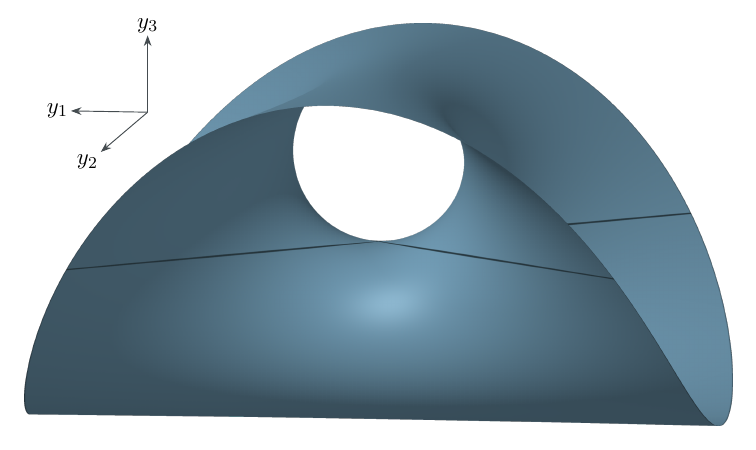}
\caption{The nodal set of $W$ is the smooth cubic algebraic
surface $\{y \in \R^3: (|y|^2-1)y_3+y_1^2-y_2^2=0\}$, shown here inside
$B_{2.2}(0)$. The dark lines are $\{y \in \R^3: y_3=0,\ y_1=\pm y_2\}$.}
\label{fig:W-nodal}
\end{figure} 

Once we have $W$ at hand, one of the main difficulties we must face is showing that every solution $v\in\dot H^1(\R^3)$ of the linearized equation
\[
 -\Delta v=5W^4v\quad\text{in }\R^3,
\]
with the symmetries of Theorem \ref{thm:main} is a multiple of the dilation mode $Z:= \frac12W+x\cdot\nabla W$. To this end, we transfer the linearized equation to $\mathbb S^3$ and expand its solutions in Fourier series in the two angular variables. Each Fourier mode is governed by an ODE. Combining the classification of the third and fourth authors \cite{NP} with our symmetries, we rule out most modes. Apart from dilation, the only possible nontrivial  modes have a single nonzero angular frequency
$m\geq2$. Regarding $m$ as a real parameter, the corresponding
ODE admits a nonzero regular solution for only one value $m>1$.
In Appendix~\ref{app:angular}, we prove that this value lies strictly between
$8$ and $9$. It therefore cannot be an integer, which rules
out these additional Fourier modes.

%To this end, we transfer the  linearized equation to $\mathbb S^3$ and expand its solutions in Fourier series in the two angular variables. Each Fourier coefficient then satisfies an ordinary differential equation. Combining the classification of the third and fourth authors \cite{NP} with our symmetries, we rule out most modes. Apart from dilation, the only possible additional modes have a single nonzero angular frequency $m\geq2$. Regarding $m$ as a real parameter, the corresponding ordinary differential equation admits a nonzero solution bounded at both endpoints for only one value $m>1$. In Appendix~A, we prove that this value lies strictly between $8$ and $9$. It therefore cannot be an integer, which rulesout these additional Fourier modes.  

%To this end, we transfer the linearized equation to the sphere and decompose its solutions into angular modes in the two factors. The classification of the third and fourth authors \cite{NP}, together with the imposed symmetries, excludes most of these modes. A possible additional mode with a single nonzero angular frequency $m\geq2$ would require $m^2=\Lambda_*$, where $\Lambda_*$ is a distinguished spectral value of a singular Sturm--Liouville problem. In Appendix~A, we prove the strict bounds
%\[
% 64<\Lambda_*<81,
%\]
%which exclude this possibility. The argument is analytic and combines explicit bounds for the one-dimensional profile with suitable comparison functions. The remaining modes, related by symmetry, give precisely the dilation direction.

Having established this nondegeneracy, we look for solutions of \eqref{eq:BN}
close to the rescaled functions
$W_\delta(x):=\delta^{-1/2}W(x/\delta)$, where $\delta>0$
is still to be determined. These functions do not satisfy
the Dirichlet boundary condition so we need to project them. We denote the corresponding Dirichlet orthogonal projections by $PW_\delta \in H_0^1(\mathbf{B})$. Note that these projections
preserve the symmetries of $W$. To determine the size of $\delta$, we compute the energy of $PW_\delta$. The leading contribution from imposing
the Dirichlet boundary condition is $2\pi|D|^2\delta^3$, while the
linear perturbation contributes $-\varepsilon M\delta^2/2$. These terms have the same order when $\delta$ is proportional to $\varepsilon$, which
leads us to write $\delta=\varepsilon d$.

Now, for $d$ on a fixed compact interval of $(0,\infty)$, the
nondegeneracy allows us to solve the equation
orthogonally to the projected dilation mode. Indeed, a contraction
argument gives a correction $\phi_{\varepsilon,d}$ with
$\|\phi_{\varepsilon,d}\|_{H_0^1(\B)}\leq C\varepsilon^2$.
At this point, it remains to choose $d$ on the fixed compact interval so that
$PW_{\varepsilon d}+\phi_{\varepsilon,d}$ solves the full equation \eqref{eq:BN}, and not just the projected one. This is equivalent to finding a critical point of its reduced energy as a function of $d$. This function has the expansion
\[
 \frac13\int_{\R^3}W^6\,dx
 +\varepsilon^3\left(2\pi|D|^2d^3-\frac12Md^2\right)
 +O(\varepsilon^4),
\]
uniformly on the chosen compact interval. The polynomial in parentheses has a strict minimum at $d_*$. Thus, minimizing the reduced energy on a compact
neighborhood of $d_*$ gives an interior critical point
$d_\varepsilon$, and its quadratic growth yields
$|d_\varepsilon-d_*|\leq C\sqrt{\varepsilon}$. We then
set $\delta_\varepsilon=\varepsilon d_\varepsilon$.
The estimates for the projection and the correction
give the convergence in Theorem~\ref{thm:main} $(i)$.
Finally, the symmetries imply the nodal diameters in Theorem \ref{thm:main} $(ii)$ and,
together with this convergence, the equal weights in Theorem \ref{thm:main} $(iii)$.  
%the {\color{magenta} \st{concentration formula} Is this item (iii) in Thm. \ref{thm:main}? *** maybe cite the equation by the number ***}.

\subsection{Related literature}\label{sec:related-literature}
 The difference between three and higher dimensions in \eqref{BNP} discussed at the beginning of the introduction can be interpreted in terms of the local square integrability of the fundamental solution of the Laplacian. In \cite{Jannelli} Jannelli shows how this property, which holds in dimension three and fails in dimensions $n\geq4$, leads to the appearance of a positive threshold for the parameter, namely $\lambda_1/4$ for $\mathbf{B}$.

This threshold also admits a characterization in terms of the Robin function. For $0<\varepsilon<\lambda_1$, let $G_\varepsilon$ denote the Dirichlet Green function of $-\Delta-\varepsilon$ in $\B$, and define
\[
 R_\varepsilon(x):=\lim_{y\to x}\left(\frac{1}{4\pi|x-y|}-G_\varepsilon(x,y)\right).
\]
Druet's criterion \cite{Druet} (see also \cite{Brezis2} for previous partial results) characterizes the existence of positive solutions of \eqref{eq:BN} by the condition $\min_{\B}R_\varepsilon<0$. At the threshold,
\[
 \min_{\B}R_{\lambda_1/4}=R_{\lambda_1/4}(0)=0.
\]
The corresponding concentration mechanism is studied by del Pino, Dolbeault and Musso \cite{DDM}, who construct positive solutions concentrating at the origin as $\varepsilon\downarrow\lambda_1/4$.
Thus, the vanishing minimum of the Robin function identifies both the limiting parameter and the concentration point.

Concerning sign-changing solutions of \eqref{eq:BN}, Ben Ayed, El Mehdi and Pacella \cite{BEP} prove that, for $0<\varepsilon<\lambda_1/4$, there is no such solution satisfying
\[
 \int_{\B}|u|^6\,dx\leq2S^{3/2},
\]
where $S$ denotes the optimal constant in the Sobolev inequality. More precisely, they show that the integral of $|u|^6$ over each nodal domain must exceed $S^{3/2}$. Their result therefore leaves open the existence of solutions above this energy level. 

As already mentioned, Sun, Wei and Yang  \cite{SWYsmall, SWYfull} prove the existence of such solutions. Their constructions use the Yamabe solutions of del Pino, Musso, Pacard and Pistoia \cite{DMPP}, whose profiles consist of a central positive bubble surrounded by many negative ones arranged on a regular polygon. A Kelvin transformation based at a nodal point improves their decay to $|x|^{-2}$, making them suitable building blocks. In the  construction for $\epsilon > 0$ sufficiently small (\hspace{-0.002cm}\cite{SWYsmall}), one transformed profile concentrates near the origin, and the reduced problem involves six parameters. On the other hand, the construction for arbitrary $\epsilon > 0$ (\hspace{-0.002cm}\cite{SWYfull}) arranges many transformed profiles with alternating signs near the boundary and requires an inner--outer gluing argument together with precise interaction estimates. 

Our simple construction gives new solutions of \eqref{eq:BN} for $\epsilon > 0$ sufficiently small, and it shares with \cite{SWYsmall,SWYfull} the idea of improving the decay of a sign-changing Yamabe solution. The simplification comes from the choice of the Fern\'andez--Petean solution $W$: its nodal geometry is explicit, and its symmetries allow us to eliminate every kernel direction except dilation, leaving a reduced problem in a single parameter.

\section{The Yamabe solution and its nondegeneracy}\label{sec:entire}

In this section we construct the solution $W$ of \eqref{eq:Yamabe}
used in the proof of Theorem~\ref{thm:main} and show that its linearized kernel
in the prescribed symmetry class is generated by dilation. We
first establish the properties of $W$ needed for the construction
in the ball and then study the kernel through the corresponding
equation on the sphere.

\subsection{The symmetric solution}\label{sec:geometry}

We start from a  symmetric single--node solution of the spherical Yamabe equation \eqref{sym:geom-sphere}  as in \cite{NP} and choose the stereographic pole on its nodal set. We then establish the decay estimates needed
in Section~\ref{sym:sec-energy} and verify the symmetries in
\eqref{eq:euclidean-sym}. In particular, we compute the nonzero vector $D$
appearing in \eqref{eq:intro-d} and describe the nodal set of $W$.

We first describe the spherical profile. For
$Y=(Y_1,Y_2,Y_3,Y_4)\in\mathbb R^4$, we denote its two blocks by
$Y^{(1)}:=(Y_1,Y_2)$ and $Y^{(2)}:=(Y_3,Y_4)$, so that
$Y=(Y^{(1)},Y^{(2)})\in\mathbb R^2\times\mathbb R^2$.
The block interchange is the map
$(Y^{(1)},Y^{(2)})\mapsto(Y^{(2)},Y^{(1)})$.
We equip $\mathbb S^3=\{Y\in\mathbb R^4:|Y|=1\}$ with its round
metric $g$ and stress that the group $O(2)\times O(2)$ acts
orthogonally on the two blocks independently.
On the sphere, its orbits are determined by the variable
$z:=|Y^{(2)}|^2\in[0,1]$, since $|Y^{(1)}|^2=1-z$. We set
\[
 a(z):=z(1-z),\qquad c:=\frac3{16},\qquad
 \kappa:=\left(\frac34\right)^{1/4},
\]
and use the solution $w\in C^\infty([0,1])$ obtained from
the construction of Fern\'andez and Petean
\cite{FP}. In the present case of
two blocks of equal dimension, their shooting argument allows one
to choose a profile whose first zero is at the midpoint. Odd
reflection across this point gives the required symmetry, as
explained by the third and fourth authors in \cite[Section~2]{NP}.
In our variable $z$, this profile satisfies
\begin{equation}\label{sym:geom-ode}
 (aw')'+c(w^5-w)=0,\qquad
 w(1-z)=-w(z),\qquad w'(z)<0,\qquad\textup{for }0<z<1.
\end{equation}
In particular, $w(1/2)=0$ and $A:=w(0)=-w(1)>0$. To relate this
notation to that of \cite{NP}, their variable is
$r=2\arcsin\sqrt z\in[0,\pi]$, so that
\[
 w_{\rm NP}(r)=w\bigl(\sin^2(r/2)\bigr).
\]
The profile starts at $w_{\rm NP}(0)=A$ and has its first zero at
$r=\pi/2$. With this choice of sign, the profile is unique by
\cite[Lemma~4.7]{NP}.

Having this notation at hand, we define
\[
 V(Y):=\kappa w(|Y^{(2)}|^2),\qquad Y\in\mathbb S^3.
\]
The function $V$ is a smooth $O(2)\times O(2)$-invariant solution of
\begin{equation}\label{sym:geom-sphere} 
 -\Delta_g V+\frac34 V=V^5\quad\textup{on }\mathbb S^3.
\end{equation}
Its nodal set is the Clifford torus
\[
 \mathcal N_V:=\{Y\in\mathbb S^3:V(Y)=0\}=\{Y\in\mathbb S^3:|Y^{(1)}|=|Y^{(2)}|=1/\sqrt2\}.
\]
Moreover, $\nabla_g V$ does not vanish on $\mathcal N_V$, and exchanging
the two blocks changes the sign of $V$. These properties follow from
\cite[Remark~1.3 and Section~2]{NP}, with the normalization $\kappa^4=3/4$.

We choose the stereographic pole on $\mathcal N_V$, where $V=0$ and
$\nabla_gV\ne0$, so that the resulting solution of \eqref{eq:Yamabe} has finite $L^2(\R^3)$ norm. We also choose the pole to be fixed
by the block interchange, and take two directions tangent to
$\mathcal N_V$ and one normal to it within the sphere. With the choice
below, the block interchange induces the signed interchange
in \eqref{eq:euclidean-sym}.

More precisely, if $e_1,\ldots,e_4$ denote the standard basis of
$\mathbb R^4$, we choose
\begin{equation}\label{sym:geom-pole}
 p_0:=\frac{e_1+e_3}{\sqrt2},\qquad
 b_1:=e_2,\quad b_2:=e_4,\quad b_3:=\frac{e_1-e_3}{\sqrt2}.
\end{equation}
Then $p_0\in\mathcal N_V$ and $(b_1,b_2,b_3)$ is an orthonormal basis
of $T_{p_0}\mathbb S^3$. Projecting the Euclidean gradient
of $z$ onto $T_{p_0}\mathbb S^3$ gives
\begin{equation}\label{sym:geom-pgrad}
 \nabla_g z(p_0)=\sqrt2\,e_3-p_0=-b_3,\qquad
 \nabla_g V(p_0)=-\kappa w'(1/2)b_3\ne0.
\end{equation}
Thus $b_1$ and $b_2$ are tangent to $\mathcal N_V$ at $p_0$, whereas
$b_3$ is normal to this torus within the sphere. The vanishing of
$V$ at $p_0$ and the nonvanishing of its derivative in the $b_3$
direction will determine the decay of $W$.

We now obtain a solution of \eqref{eq:Yamabe} from the spherical
profile through stereographic projection from $p_0$. For $x=(x_1,x_2,x_3)\in\R^3$, let
$\iota x:=x_1b_1+x_2b_2+x_3b_3$. We identify $\R^3$ with
$T_{p_0}\mathbb S^3$ through this linear isometry and define
\begin{equation}\label{sym:geom-stereo}
 h(x):=\frac2{1+|x|^2},\qquad
 \sigma(x):=h(x)\iota x+(1-h(x))p_0,\qquad
 W(x):=h(x)^{1/2}V(\sigma(x)).
\end{equation}
Here $\sigma$ is the inverse stereographic projection from the pole
$p_0$. Indeed, using $\iota x\perp p_0$, we compute
\[
 |\sigma(x)|^2=h(x)^2|x|^2+(1-h(x))^2=1,
 \qquad 1-\sigma(x)\cdot p_0=h(x)>0.
\]
Conversely, if $Y\in\mathbb S^3\setminus\{p_0\}$, the vector
\[
 \frac{Y-(Y\cdot p_0)p_0}{1-Y\cdot p_0}\in T_{p_0}\mathbb S^3
\]
has squared length $(1+Y\cdot p_0)/(1-Y\cdot p_0)$. Its components
in the basis $(b_1,b_2,b_3)$ therefore give the unique $x$ such that
$\sigma(x)=Y$. In particular, $\sigma(0)=-p_0$ and
$\sigma(x)\to p_0$ as $|x|\to\infty$.

The pullback of the round metric under $\sigma$ is
$\sigma^*g=h^2(dx_1^2+dx_2^2+dx_3^2)$. By conformal covariance,
for every $v\in C^\infty(\mathbb S^3)$ we have
\begin{equation}\label{sym:geom-conformal}
 -\Delta\bigl(h^{1/2}(v\circ\sigma)\bigr)
 =h^{5/2}\big[(-\Delta_g+\frac34)v\big]\circ\sigma.
\end{equation}
Taking $v=V$ and using \eqref{sym:geom-sphere}, we conclude that
$W\in C^\infty(\R^3)$ and solves \eqref{eq:Yamabe}.

Having constructed $W$, we turn to its behavior at infinity. The
following estimates will be used to control both the Dirichlet
projection and the $L^2(\R^3)$ norm of its dilations.

\begin{lemma}\label{lem:geom-decay}
For the nonzero vector
\begin{equation}\label{sym:geom-dipole}
 D:=-2\sqrt2\,\kappa w'(1/2)(0,0,1),
\end{equation}
and every multi-index $\alpha\in\mathbb N_0^3$, there exists a
constant $C_\alpha>0$ such that
\begin{equation}\label{sym:geom-decay}
 \left|\partial^\alpha\left(W(x)-\frac{D\cdot x}{|x|^3}\right)\right|
 \leq C_\alpha |x|^{-3-|\alpha|}\qquad\textup{for }|x|\geq1.
\end{equation}
Here
$|\alpha|=\alpha_1+\alpha_2+\alpha_3$ and
$\partial^\alpha=\partial_1^{\alpha_1}\partial_2^{\alpha_2}
\partial_3^{\alpha_3}$.
In particular, $W\in H^1(\R^3)$ and
$W\in L^q(\R^3)$ for every $3/2<q<\infty$.
\end{lemma}

\begin{proof}
We use the Kelvin transform to express the behavior at infinity in
terms of a smooth function near the origin. For $\xi\in\R^3$, set
\[
 \tau(\xi):=h(\xi)\iota\xi+(h(\xi)-1)p_0,
 \qquad K(\xi):=h(\xi)^{1/2}V(\tau(\xi)).
\]
As for $\sigma$, one checks that $|\tau(\xi)|=1$. Hence $K$ is smooth
near $0$, with $\tau(0)=p_0$. For $x\ne0$, let
$\xi=x/|x|^2$. The identities
\[
 h(\xi)=|x|^2h(x),\qquad
 h(\xi)\iota\xi=h(x)\iota x,\qquad
 h(\xi)-1=1-h(x)
\]
show that $\tau(\xi)=\sigma(x)$. Therefore
\[
 W(x)=|x|^{-1}K\left(\frac{x}{|x|^2}\right).
\]
\indent Since $V(p_0)=0$, we have $K(0)=0$. Moreover,
$h(0)=2$, $\nabla h(0)=0$ and $\partial_i\tau(0)=2b_i$, so
\[
 \partial_iK(0)=2\sqrt2\,\nabla_g V(p_0)\cdot b_i.
\]
By \eqref{sym:geom-pgrad}, this identifies $\nabla K(0)$ with the
vector $D$ in \eqref{sym:geom-dipole}. Taylor's formula with integral remainder gives
\[
 K(\xi)=D\cdot\xi+\sum_{i,j=1}^3\xi_i\xi_j k_{ij}(\xi),\qquad
 k_{ij}(\xi):=\int_0^1(1-t)\partial_i\partial_jK(t\xi)\,dt.
\]
The functions $k_{ij}$ are smooth near $0$.
Substitution in the Kelvin identity yields
\[
 W(x)-\frac{D\cdot x}{|x|^3}
 =\sum_{i,j=1}^3\frac{x_ix_j}{|x|^5}
                  k_{ij}\left(\frac{x}{|x|^2}\right)
\]
for all sufficiently large $|x|$. To obtain the derivative estimates, observe that the functions $x_ix_j/|x|^5$ are
homogeneous of degree $-3$, so their derivatives of order $m$ are
$O(|x|^{-3-m})$. Similarly, the derivatives of order $m$ of
$x/|x|^2$ are $O(|x|^{-1-m})$. All derivatives of $k_{ij}$ are
bounded on a sufficiently small closed ball. The product and chain
rules therefore give \eqref{sym:geom-decay} for large $|x|$.
Increasing $C_\alpha$ to cover the remaining compact annulus proves
the estimate for $|x|\geq1$.

In particular, smoothness on compact sets and
\eqref{sym:geom-decay} imply
\[
 |W(x)|\leq\frac{C}{(1+|x|)^2},\qquad
 |\nabla W(x)|\leq\frac{C}{(1+|x|)^3}.
\]
These bounds imply $W\in H^1(\R^3)$ and
$W\in L^q(\R^3)$ for every $3/2<q<\infty$, as claimed.
\end{proof}

We also record the energy identity. Multiplying \eqref{eq:Yamabe}
by $W$ and integrating by parts on $B_R:=B_R(0)$, we have
\[
 \int_{B_R}|\nabla W|^2\,dx
 =\int_{B_R}W^6\,dx+\int_{\partial B_R}W\,\partial_rW\,dS.
\]
The boundary term has absolute value at most $CR^{-3}$, since
$|W|\leq CR^{-2}$ and $|\nabla W|\leq CR^{-3}$ on $\partial B_R$.
The integrability established above justifies letting $R\to\infty$.
Consequently,
\begin{equation}\label{sym:geom-energy}
 \int_{\R^3}|\nabla W|^2\,dx
 =\int_{\R^3}W^6\,dx,\qquad
 E_W:=\frac13\int_{\R^3}W^6\,dx,\qquad
 M:=\int_{\R^3}W^2\,dx < +\infty.
\end{equation}

It remains to verify the symmetries required in the construction
and to describe their consequences for the nodal set. We consider
the orthogonal maps
\[
 R_1x:=(-x_1,x_2,x_3),\qquad
 R_2x:=(x_1,-x_2,x_3),\qquad
 Sx:=(x_2,x_1,-x_3).
\]
Let $G$ be the group they generate. Since
\[
 R_1^2=R_2^2=S^2=\operatorname{Id},\qquad
 R_1R_2=R_2R_1,\qquad SR_1S=R_2,
\]
every element can be written as $R_1^iR_2^jS^\ell$, with
$i,j,\ell\in\{0,1\}$. These eight maps are distinct: the four with
$\ell=0$ give the independent sign changes of $x_1$ and $x_2$,
whereas the four with $\ell=1$ also interchange these coordinates
and reverse $x_3$. We define
\[
 \chi(R_1^iR_2^jS^\ell):=(-1)^\ell.
\]
Every $g\in G$ acts on the third coordinate by
$(gx)_3=\chi(g)x_3$. Applying this identity to a product shows that
$\chi(g_1g_2)=\chi(g_1)\chi(g_2)$, so $\chi$ is a character of $G$.
For a function $u$ on a $G$-invariant set $\Omega\subset\R^3$,
we write the Euclidean symmetries as
\begin{equation}\label{eq:euclidean-sym}
 u(-x_1,x_2,x_3)=u(x_1,-x_2,x_3)=u(x),\qquad
 u(x_2,x_1,-x_3)=-u(x),
\end{equation}
for all $x\in\Omega$. These are equivalent to
$u(gx)=\chi(g)u(x)$ for every $g\in G$ and $x\in\Omega$.

To relate these maps to the spherical symmetries, for
$Y=(Y_1,Y_2,Y_3,Y_4)\in\mathbb S^3$ define
\[
 \widehat R_1Y:=(Y_1,-Y_2,Y_3,Y_4), \qquad \widehat R_2Y:=(Y_1,Y_2,Y_3,-Y_4), \qquad \widehat SY:=(Y_3,Y_4,Y_1,Y_2).
\]
For a function $u$ on $\mathbb S^3$, the spherical symmetries are
\begin{equation}\label{eq:sphere-sym}
 u(\widehat R_1Y)=u(\widehat R_2Y)=u(Y),\qquad
 u(\widehat SY)=-u(Y).
\end{equation}
We then define the symmetric subspaces
\[
 \begin{aligned}
 \dot{\mathcal{H}}^1(\R^3)
   &:=\{u\in\dot{H}^1(\R^3):u\text{ satisfies }\eqref{eq:euclidean-sym}\},\\
 \mathcal{H}^1(\mathbb S^3)
   &:=\{u\in H^1(\mathbb S^3):u\text{ satisfies }\eqref{eq:sphere-sym}\},
 \end{aligned}
\]
where the symmetry identities are understood almost everywhere.

\begin{lemma}\label{lem:geom-symmetry}
The spherical solution $V$ belongs to $\mathcal{H}^1(\mathbb S^3)$
and the entire solution $W$ belongs to $\dot{\mathcal{H}}^1(\R^3) \cap L^2(\R^3)$.
Moreover, it follows that
\begin{equation}\label{sym:geom-nodal}
 \mathcal N_W:=\{x\in\R^3:W(x)=0\}=\{x\in\R^3:(|x|^2-1)x_3+x_1^2-x_2^2=0\}.
\end{equation}
\end{lemma}

\begin{proof}
The maps $\widehat R_1$, $\widehat R_2$ and $\widehat S$ fix $p_0$.
On the chosen tangent basis,
$\widehat R_1$ reverses $b_1$, $\widehat R_2$ reverses $b_2$, and
each fixes the other two basis vectors. Also, $\widehat S$ exchanges
$b_1$ and $b_2$ and sends $b_3$ to $-b_3$. Consequently,
\[
 \widehat R_i\iota x=\iota R_ix\quad\text{for }i=1,2,\qquad
 \widehat S\iota x=\iota Sx.
\]
Since $h$ is radial, the formula for $\sigma$ gives
\begin{equation}\label{sym:geom-equivariance}
 \sigma(R_ix)=\widehat R_i\sigma(x)\quad\text{for }i=1,2,\qquad
 \sigma(Sx)=\widehat S\sigma(x).
\end{equation}
The maps $\widehat R_1$ and $\widehat R_2$ preserve $|Y^{(2)}|^2$,
while $\widehat S$ replaces it by $1-|Y^{(2)}|^2$. Thus $V$ satisfies
\eqref{eq:sphere-sym} by \eqref{sym:geom-ode}. Since $V$ is smooth,
this gives $V\in\mathcal{H}^1(\mathbb S^3)$. Substituting these
identities into
\eqref{sym:geom-stereo} proves that $W$ satisfies \eqref{eq:euclidean-sym}.
Together with Lemma~\ref{lem:geom-decay}, this yields
$W\in\dot{\mathcal{H}}^1(\R^3) \cap L^2(\R^3)$.

We next compute the nodal set. Let
$F(Y):=|Y^{(1)}|^2-|Y^{(2)}|^2=1-2z$. Since $w$ is strictly decreasing and
vanishes at $1/2$, $V(Y)$ has the same sign as $F(Y)$. The conformal
factor is positive, so $W(x)$ has the same sign as $F(\sigma(x))$.
Writing the four components of \eqref{sym:geom-stereo}, we find
\[
 \sigma(x)=\left(
 \frac{1-h(x)+h(x)x_3}{\sqrt2},\ h(x)x_1,\
 \frac{1-h(x)-h(x)x_3}{\sqrt2},\ h(x)x_2\right).
\]
Then, observe that
\[
 F(\sigma(x))=2h(x)(1-h(x))x_3+h(x)^2(x_1^2-x_2^2)=h(x)^2\bigl((|x|^2-1)x_3+x_1^2-x_2^2\bigr),
\]
because $2(1-h(x))=h(x)(|x|^2-1)$. This proves
\eqref{sym:geom-nodal}.
\end{proof}

\begin{remark}\label{rem:geom-nodal}
$\ $
\begin{enumerate}
\item On the unit sphere, \eqref{sym:geom-nodal} reduces to
$x_1^2=x_2^2$, so $\mathcal N_W\cap\partial\B$ consists of the two great circles
cut out by $x_1=x_2$ and $x_1=-x_2$.

\item Every continuous function $u$ on $\R^3$ or $\B$ satisfying
\eqref{eq:euclidean-sym} vanishes on the parts of the lines
$x_3=0$, $x_1=x_2$ and $x_3=0$, $x_1=-x_2$ contained in its domain.
Indeed, if $x=(s,s,0)$, then $Sx=x$, so
$u(x)=u(Sx)=-u(x)$, and hence $u(x)=0$. If $x=(s,-s,0)$, then
$R_1R_2Sx=x$ and $\chi(R_1R_2S)=-1$, so the same argument applies.
When the symmetries are initially given almost everywhere,
continuity makes the identities pointwise and justifies these
conclusions also on the fixed lines. Inside $\B$, these lines give the two diameters
\[
 \{(s,s,0):|s|<1/\sqrt2\},\qquad
 \{(s,-s,0):|s|<1/\sqrt2\}.
\]
This last conclusion depends only on the symmetries. In particular,
it will apply to the corrected solution in the ball as soon as its
continuity has been established.
\end{enumerate}
\end{remark}

\subsection{The kernel in the symmetry class}\label{sec:spectrum}

We now study the linearizations of \eqref{eq:Yamabe} and
\eqref{sym:geom-sphere} at $W$ and $V$, respectively. We denote
the corresponding operators by
\[
 L_W:=-\Delta-5W^4,\qquad
 L_V:=-\Delta_g+\frac34-5V^4,
\]
and define their kernels in the symmetry spaces by
\[
 \mathcal K_W:=\{v\in\dot{\mathcal{H}}^1(\R^3):L_Wv=0\}, \qquad \mathcal K_V:=\{\Psi\in\mathcal{H}^1(\mathbb S^3):L_V\Psi=0\}.
\]
The equations in these definitions are understood in the weak
sense. In particular, $v\in\mathcal K_W$ if and only if
$v\in\dot{\mathcal{H}}^1(\R^3)$ and
\[
 \int_{\R^3}\nabla v\cdot\nabla\eta\,dx
 =5\int_{\R^3}W^4v\eta\,dx
 \qquad\text{for all }\eta\in C_c^\infty(\R^3).
\]
Our aim is to show that the kernel in the symmetry class is
generated by differentiation with respect to the scale. More
precisely, we prove the following.

\begin{proposition}\label{prop:restricted-kernel}
The space $\mathcal K_W$ is
one-dimensional and is spanned by
$
 Z(x):=\frac12W(x)+x\cdot\nabla W(x).
$
\end{proposition}

We first transfer the problem to the sphere, where the potential
is smooth and depends only on $z=|Y^{(2)}|^2$. We then decompose a
kernel element into angular modes and use the symmetries to relate
their coefficients. The estimates in Appendix~\ref{app:angular}
will exclude the possible additional modes allowed by the
classification of the third and fourth authors. To complete the proof, we
identify the remaining direction with $Z$.

First, to identify the two kernels, recall the functions $h$, $\sigma$
and $V$ from
Subsection~\ref{sec:geometry}. For $\Psi\in C^\infty(\mathbb S^3)$,
we set
\[
 \mathcal S\Psi:=h^{1/2}(\Psi\circ\sigma).
\]
Thus $\mathcal SV=W$. For this classical stereographic correspondence,
see \cite[Lemmas~1--2]{Ding}. Also, note that the map
$\mathcal S$ extends to a continuous linear isomorphism from
$H^1(\mathbb S^3)$ onto $\dot{H}^1(\R^3)$. On the other hand, by
\eqref{sym:geom-conformal} and a change of variables, for every
$\Psi,\Phi\in H^1(\mathbb S^3)$ we have
\[
 \int_{\R^3}\nabla(\mathcal S\Psi)\cdot\nabla(\mathcal S\Phi)\,dx =\int_{\mathbb S^3} \left(\langle\nabla_g\Psi,\nabla_g\Phi\rangle_g +\frac34\Psi\Phi\right)d\mathcal{V}_g, \qquad \int_{\R^3}W^4(\mathcal S\Psi)(\mathcal S\Phi)\,dx =\int_{\mathbb S^3}V^4\Psi\Phi\,d \mathcal{V}_g.
\]
Together with \eqref{sym:geom-equivariance}, these formulas give
\[
 \mathcal S(\mathcal K_V)=\mathcal K_W,\qquad
 \mathcal S\bigl(\mathcal{H}^1(\mathbb S^3)\bigr)
      =\dot{\mathcal{H}}^1(\R^3).
\]
By elliptic regularity, every element of $\mathcal K_V$ is smooth
on $\mathbb S^3$. The definition of $\mathcal S$ then gives
smoothness of every element of $\mathcal K_W$ on $\R^3$.

We next describe the angular decomposition and the endpoint
behavior of its coefficients. Let $v\in\mathcal K_W$ and let
$\Psi=\mathcal S^{-1}v$. Then $\Psi\in\mathcal K_V$ and is smooth.
We now expand this function in the two angular variables, keeping the variable
$z=|Y^{(2)}|^2$ fixed.

On the open subset
$\{Y\in\mathbb S^3:0<|Y^{(2)}|^2<1\}$, we write
\[
 Y=\bigl(\sqrt{1-z}\,e(\beta),\sqrt z\,e(\gamma)\bigr),
 \qquad e(\theta):=(\cos\theta,\sin\theta),
 \qquad \beta,\gamma\in\R/(2\pi\mathbb Z).
\]
For each fixed $z\in(0,1)$, the two angles parametrize the torus
$\{|Y^{(1)}|^2=1-z,\ |Y^{(2)}|^2=z\}$. We use the same letter for the
expression of $\Psi$ in these coordinates, namely
\[
 \Psi(z,\beta,\gamma):=
 \Psi\bigl(\sqrt{1-z}\,e(\beta),\sqrt z\,e(\gamma)\bigr).
\]
Thus $\Psi(z,\cdot,\cdot)$ is a smooth function that is
$2\pi$-periodic in each angular variable.

In these coordinates, the reflections $\widehat R_1$, $\widehat R_2$
and the block interchange $\widehat S$ act as
\[
 \widehat R_1:(z,\beta,\gamma)\mapsto(z,-\beta,\gamma),\quad
 \widehat R_2:(z,\beta,\gamma)\mapsto(z,\beta,-\gamma),\quad
 \widehat S:(z,\beta,\gamma)\mapsto(1-z,\gamma,\beta).
\]
Consequently,
\[
 \Psi(z,-\beta,\gamma)=\Psi(z,\beta,-\gamma) =\Psi(z,\beta,\gamma), \qquad \Psi(1-z,\gamma,\beta)=-\Psi(z,\beta,\gamma).
\]
In particular, every Fourier coefficient containing a sine factor
vanishes. For nonnegative integers $j,\ell$, set
$E_{j\ell}(\beta,\gamma):=\cos(j\beta)\cos(\ell\gamma)$ and
$\mathbb T^2:=(\mathbb R/(2\pi\mathbb Z))^2$. We define
\[
 H_{j\ell}(z):=
 \frac{\displaystyle\int_{\mathbb T^2}
   \Psi(z,\beta,\gamma)E_{j\ell}(\beta,\gamma)\,d\beta\,d\gamma}
 {\displaystyle\int_{\mathbb T^2} E_{j\ell}(\beta,\gamma)^2\,d\beta\,d\gamma}.
\]
For each fixed $z$, these cosine products form a complete
orthogonal family for functions even in both angles. Hence
\begin{equation}\label{spec:fourier}
 \Psi(z,\beta,\gamma)
 =\sum_{j=0}^\infty\sum_{\ell=0}^\infty
       H_{j\ell}(z)\cos(j\beta)\cos(\ell\gamma).
\end{equation}
In particular, $H_{j\ell}$ is the coefficient of the angular mode
with frequencies $j$ in the first block and $\ell$ in the second;
its dependence on $z$ describes how that coefficient varies from
one torus to another. Smoothness of $\Psi$ implies that the series
and all its derivatives converge uniformly in both angles and
in $z$ on compact subintervals of $(0,1)$. Thus these coefficients
determine $\Psi$ on the open subset under consideration, and
continuity determines its values on the whole sphere.

The block interchange $\widehat S$ relates coefficients with the two
frequencies exchanged. Indeed, exchanging $\beta$ and $\gamma$
in their defining integral gives
\[
 H_{j\ell}(1-z) =\frac{\displaystyle\int_{\mathbb T^2} \Psi(1-z,\gamma,\beta) \cos(j\gamma)\cos(\ell\beta)\,d\beta\,d\gamma} {\displaystyle\int_{\mathbb T^2} E_{j\ell}^2\,d\beta\,d\gamma} =-H_{\ell j}(z),
\]
since the denominator is unchanged when $j$ and $\ell$ are
exchanged. Equivalently,
\begin{equation}\label{spec:swap}
 H_{j\ell}(z)=-H_{\ell j}(1-z).
\end{equation}

We next derive the equation for these coefficients. Recall that
$a(z)=z(1-z)$ and set
\begin{equation}\label{spec:potential}
 U_0(z):=\frac3{16}\bigl(5w(z)^4-1\bigr).
\end{equation}
In these coordinates, the Laplace--Beltrami operator takes the form
\[
 \Delta_g=4\partial_z(a\partial_z)
          +\frac1{1-z}\partial_\beta^2
          +\frac1z\partial_\gamma^2.
\]
Projecting the spherical linearized equation onto $E_{j\ell}$,
we may differentiate under the angular integral because $\Psi$
is smooth for $0<z<1$. Periodic integration by parts in the angles
then gives
\[
 -4(aH_{j\ell}')'
 +\left(\frac{j^2}{1-z}+\frac{\ell^2}{z}
                     +\frac34-5\kappa^4w^4\right)H_{j\ell}=0.
\]
Since $\kappa^4=3/4$, division by four shows that $H=H_{j\ell}$ solves
\begin{equation}\label{spec:separate}
 -(aH')'+q_{j\ell}H=0,\qquad
 q_{j\ell}(z):=\frac{j^2}{4(1-z)}+\frac{\ell^2}{4z}-U_0(z),
 \qquad 0<z<1.
\end{equation}

We call a solution of \eqref{spec:separate} \emph{regular} if it
is bounded at both endpoints. Since $\Psi$ is smooth on
$\mathbb S^3$, all its Fourier coefficients are regular. Under
$z=\sin^2(r/2)$, equation~\eqref{spec:separate} becomes
\cite[(3.1)]{NP} with $k=2$, and our definition agrees with the
one given in the endpoint discussion following that equation.

We now exclude the modes for which both angular frequencies are
positive. By \cite[Lemma~7.1]{NP}, we have $H_{j\ell}=0$ whenever
$j,\ell\geq1$ and $(j,\ell)\ne(1,1)$. For the remaining mode,
\cite[Lemma~6.1]{NP} gives, in our coordinates,
\[
 H_{11}(z)=\lambda\sqrt{z(1-z)}\,w'(z)
\]
for some constant $\lambda$. Differentiating $w(1-z)=-w(z)$ gives
$w'(1-z)=w'(z)$, so $H_{11}(1-z)=H_{11}(z)$. On the other hand,
\eqref{spec:swap} gives $H_{11}(1-z)=-H_{11}(z)$, and hence
$H_{11}=0$. Therefore,
\begin{equation}\label{spec:positive-modes}
 H_{j\ell}=0\qquad\text{for all }j,\ell\geq1.
\end{equation}

It remains to consider the modes for which at least one angular
frequency is zero. Here we use the nondegeneracy in the fully
$O(2)\times O(2)$-invariant class and the criterion for a single
nonzero angular frequency proved by the third and fourth authors~\cite{NP}.

\begin{lemma}\label{lem:spec-one-frequency}
Let $\Psi\in\mathcal K_V$, with
Fourier coefficients $H_{j\ell}$ as in \eqref{spec:fourier}.
Then
\[
 H_{00}=0,\qquad H_{m0}=H_{0m}=0\quad\textup{for every integer }m\geq2.
\]
\end{lemma}

\begin{proof}
By the definition of the Fourier coefficients,
\[
 H_{00}(z)=\frac1{(2\pi)^2}
 \int_{\mathbb T^2}\Psi(z,\beta,\gamma)\,d\beta\,d\gamma.
\]
Set
\[
 \widehat H_{00}(Y):=H_{00}(|Y^{(2)}|^2).
\]
This function is smooth and $O(2)\times O(2)$-invariant.
Taking $j=\ell=0$ in \eqref{spec:separate} gives $L_V\widehat H_{00}=0$.
The nondegeneracy in this invariant class,
\cite[Theorem~B(ii)]{NP}, yields $\widehat H_{00}=0$, and hence $H_{00}=0$.

Let now $m\geq2$. By \eqref{spec:swap}, it suffices to exclude a
nonzero coefficient $H_{m0}$. To identify the corresponding
spectral problem, set
\[
 t:=1-2z,\qquad b(t):=H_{m0}((1-t)/2),\qquad
 p(t):=1-t^2,
\]
and write
\[
 \rho(t):=\frac1{2(1+t)},\qquad
 \mathcal U(t):=U_0((1-t)/2).
\]
Here $U_0$ is the potential defined in \eqref{spec:potential}.
Since $a(z)=p(t)/4$ and $dt/dz=-2$, we have
$(aH_{m0}')'(z)=(pb')'(t)$. Moreover,
$m^2/[4(1-z)]=m^2\rho(t)$. Equation~\eqref{spec:separate}
therefore becomes
\[
 L_{m^2}b=0,\qquad
 L_\lambda b:=-(pb')'+(\lambda\rho-\mathcal U)b.
\]
We define
\begin{equation}\label{np:vari}
 \Lambda_*:=\sup_{0\ne b\in\mathbf{H}}
 \frac{\displaystyle\int_{-1}^1(\mathcal U b^2-p|b'|^2)\,dt}
      {\displaystyle\int_{-1}^1\rho b^2\,dt},\qquad
 \mathbf{H}:=\left\{b\in H^1_{\rm loc}(-1,1):
       \int_{-1}^1(p|b'|^2+\rho b^2)\,dt<\infty\right\}.
\end{equation}
The angular projection $H_{m0}(z)\cos(m\beta)$ is smooth on
$\mathbb S^3$ and thus has finite Dirichlet energy. Recalling
$t=1-2z$, we obtain
\[
 \int_{-1}^1\bigl(p|b'|^2+m^2\rho b^2\bigr)\,dt
 =2\int_0^1\left(a|H_{m0}'|^2+\frac{m^2}{4(1-z)}H_{m0}^2\right)\,dz<\infty.
\]
Since $m\geq2$, it follows that $b\in\mathbf{H}$.

In \cite[(8.1)]{NP}, take $k=2$, set $t=-\cos r$, and write
$h(r)=b(t)$. Since $dt=\sin r\,dr$, we have
\[
 \int_0^\pi \sin r\,|h'(r)|^2\,dr=\int_{-1}^1p(t)|b'(t)|^2\,dt,\qquad
 \int_0^\pi \frac{\sin r}{4\sin^2(r/2)}\,h(r)^2\,dr=\int_{-1}^1\rho(t)b(t)^2\,dt.
\]
The potentials agree by the evenness of $\mathcal U$. Moreover,
truncating the values of $b$, applying logarithmic cutoffs at
the endpoints, and mollifying in the interior show that smooth
functions compactly supported in $(-1,1)$ are dense in $\mathbf{H}$.
Thus the closed quadratic form of \cite[(8.1)]{NP} has domain
$\mathbf{H}$ in the variable $t$.

By \cite[Lemma~8.1 and Remark~8.7]{NP},
its only spectral value $\lambda>1$ has a positive eigenfunction.
This corresponds to the lowest weighted eigenvalue $-\lambda$,
so the Rayleigh variational principle identifies $\lambda$ with
the supremum in \eqref{np:vari}. Since the angular eigenvalues are $m^2$ and $m\geq2$,
a nonzero $H_{m0}$ would therefore require
$m^2=\Lambda_*$. Proposition~\ref{prop:analytic-bounds} gives
\[
 8^2<\Lambda_*<9^2.
\]
Hence, $H_{m0}=0$, and \eqref{spec:swap} also gives $H_{0m}=0$.
\end{proof}

\begin{proof}[Proof of Proposition~\ref{prop:restricted-kernel}]
Let $v\in\mathcal K_W$. By the conformal correspondence above,
we may write $v=\mathcal S\Psi$, where $\Psi\in\mathcal K_V$ is
smooth. By \eqref{spec:positive-modes} and
Lemma~\ref{lem:spec-one-frequency}, its only possibly nonzero
Fourier coefficients are $H_{01}$ and $H_{10}$.
Using \eqref{spec:fourier} and \eqref{spec:swap}, we obtain
\[
 \Psi(z,\beta,\gamma)
 =H_{01}(z)\cos\gamma-H_{01}(1-z)\cos\beta,
 \qquad 0<z<1.
\]
Thus $H_{01}$ determines $\Psi$ on this open set, and smoothness
determines it on the two remaining circles. By
\cite[Lemma~5.1]{NP}, the space of possible coefficients
$H_{01}$ has dimension at most one. Since $\mathcal S$ is an
isomorphism, $\mathcal K_W$ also
has dimension at most one.

To finish the proof, we produce a nonzero element of this kernel.
For every $t>0$, scaling \eqref{eq:Yamabe} gives
\[
 -\Delta\bigl(t^{1/2}W(tx)\bigr)
 =t^{5/2}W(tx)^5
 =\bigl(t^{1/2}W(tx)\bigr)^5.
\]
Differentiating at $t=1$ yields
\[
 Z=\frac12W+x\cdot\nabla W,\qquad -\Delta Z=5W^4Z.
\]
Orthogonal transformations commute with dilation, so the scaled
functions have the symmetries \eqref{eq:euclidean-sym} for every $t$.
Differentiation shows that $Z$ has them as well. Moreover,
Lemma~\ref{lem:geom-decay} gives
\[
 Z(x)=O(|x|^{-2}),\qquad
 \nabla Z(x)=O(|x|^{-3})
 \quad\text{as }|x|\to\infty.
\]
These decay estimates imply
$Z\in\dot{H}^1(\R^3)$, and the symmetries give
$Z\in\dot{\mathcal{H}}^1(\R^3)$.

Finally, the function $x\mapsto(D\cdot x)/|x|^3$ is homogeneous
of degree $-2$. Applying $x\cdot\nabla$ to the expansion in
\eqref{sym:geom-decay}, and using the first derivative estimate
for the remainder, we obtain
\[
 Z(x)=-\frac32\frac{D\cdot x}{|x|^3}+O(|x|^{-3}).
\]
Since $D\ne0$, setting $\theta:=D/|D|$ and letting $R\to\infty$,
we obtain $R^2Z(R\theta)\to-3|D|/2\ne0$. Thus $Z$ is nonzero and spans
the kernel in the prescribed symmetry class.
\end{proof}

\begin{remark}
In fact, $W$ is nondegenerate modulo conformal transformations
in the full space $\dot H^1(\R^3)$. Indeed, Proposition~\ref{prop:analytic-bounds}
yields
\[
 8<\alpha_*(2)=\sqrt{\Lambda_*}<9.
\]
Consequently, by \cite[Remark~8.7]{NP}, the kernel
classification in \cite[Theorem~2.1]{NP} holds also for $k=2$.
In particular,
\[
 \dim\ker_{\dot H^1(\R^3)} L_W=8,
\]
and the kernel is generated by the infinitesimal conformal
invariances of the Yamabe equation, as shown in
\cite[Section~9]{NP}. This conclusion is independent of the
choice of the stereographic projection pole by conformal
covariance.
\end{remark}

\section{The Dirichlet projection and its energy}\label{sym:sec-energy}

We now impose the Dirichlet boundary condition on the dilates
of $W$. We compute the energy of the resulting approximate
solution and estimate its error in the equation.

We use the Dirichlet scalar products
\[
 (u,v)_{H^1_0(\B)}:=\int_{\B}\nabla u\cdot\nabla v\,dx,
 \qquad (u,v)_{\dot{H}^1(\R^3)}:=\int_{\R^3}\nabla u\cdot\nabla v\,dx.
\]
The induced norm
$\|v\|_{H^1_0(\B)}=(\int_{\B}|\nabla v|^2\,dx)^{1/2}$ is
equivalent to the usual $H^1(\B)$ norm on $H^1_0(\B)$.
Zero extension identifies $H^1_0(\B)$ isometrically with a
closed subspace of $\dot{H}^1(\R^3)$. For
$f\in\dot{H}^1(\R^3)$, let $Pf\in H^1_0(\B)$ be determined by
\begin{equation}\label{sym:defP}
 (Pf,v)_{H^1_0(\B)}=(f,\widetilde v)_{\dot{H}^1(\R^3)}
 \qquad\text{for every }v\in H^1_0(\B).
\end{equation}
Recall that $\widetilde v$ denotes the extension of $v$ by zero to $\R^3$.
Thus $\widetilde{Pf}$ is the orthogonal projection of $f$ onto
the subspace of zero extensions of functions in $H^1_0(\B)$, and
\begin{equation}\label{sym:perpproj}
 (f-\widetilde{Pf},\widetilde v)_{\dot{H}^1(\R^3)}=0,
 \qquad
 \|f\|_{\dot{H}^1(\R^3)}^2=\|Pf\|_{H^1_0(\B)}^2+
                       \|f-\widetilde{Pf}\|_{\dot{H}^1(\R^3)}^2.
\end{equation}
The function $f-Pf$ is harmonic in $\B$ and, for smooth $f$,
has boundary values $f|_{\partial\B}$. Since orthogonal
transformations preserve $\B$ and the Dirichlet scalar
products, $P$ commutes with their action. In particular, it
preserves the symmetries \eqref{eq:euclidean-sym}.

We denote the symmetric subspace by
\[
 \mathcal{H}^1_0(\B):=\{u\in H^1_0(\B):u\text{ satisfies }\eqref{eq:euclidean-sym}\}.
\]
For $0<\delta\leq1$, set
\[
 W_\delta(x):=\delta^{-1/2}W(x/\delta),\qquad
 h_\delta:=W_\delta-PW_\delta\quad\text{in }\B.
\]
Then $PW_\delta\in\mathcal{H}^1_0(\B)$ satisfies
$-\Delta PW_\delta=W_\delta^5$ in $\B$, and $h_\delta$ is the
harmonic extension of $W_\delta|_{\partial\B}$. To describe
the leading term of this correction, write
\[
 F_D(x):=\frac{D\cdot x}{|x|^3}\quad\text{for }x\ne0,\qquad
 H_D(x):=D\cdot x.
\]
Recall that $D$ is defined in \eqref{sym:geom-dipole}.
The function $H_D$ is the harmonic extension to $\B$ of the
trace of $F_D$. Scaling \eqref{sym:geom-decay} gives, for every
multi-index $\alpha\in\mathbb N_0^3$ with $|\alpha|\leq1$,
\begin{equation}\label{sym:outscaled}
 |\partial^\alpha(W_\delta-\delta^{3/2}F_D)(x)|
 \leq C\delta^{5/2}|x|^{-3-|\alpha|}\qquad\text{for }|x|\geq1.
\end{equation}
We use this estimate to compute the Dirichlet energy of the
projection error, including its contributions inside and
outside the ball.

\begin{lemma}\label{sym:projcost}
For every $0<\delta\leq1$, we have
\begin{align}
 \|h_\delta\|_{L^\infty(\B)}&\leq C\delta^{3/2},
          \label{sym:h-sup}\\
 \|W_\delta-\widetilde{PW_\delta}\|_{\dot{H}^1(\R^3)}^2
        &=4\pi |D|^2\delta^3+O(\delta^4).
          \label{sym:Tdelta}
\end{align}
\end{lemma}

\begin{proof}
The maximum principle and \eqref{sym:outscaled} give
\[
 \|h_\delta-\delta^{3/2}H_D\|_{L^\infty(\B)}
 \leq\|W_\delta-\delta^{3/2}F_D\|_{L^\infty(\partial\B)}
 \leq C\delta^{5/2},
\]
which proves \eqref{sym:h-sup}. Moreover, \eqref{sym:outscaled} gives
\[
 \|W_\delta-\delta^{3/2}F_D\|_{C^1(\partial\B)}\leq C\delta^{5/2}.
\]
Consequently,
\[
 \|\nabla(h_\delta-\delta^{3/2}H_D)\|_{L^2(\B)}
 \leq C\|W_\delta-\delta^{3/2}F_D\|_{C^1(\partial\B)}
 \leq C\delta^{5/2}.
\]
Also, integration of \eqref{sym:outscaled} outside the ball yields
\[
 \|\nabla(W_\delta-\delta^{3/2}F_D)\|_{L^2(\R^3\setminus\overline{\B})}
 \leq C\delta^{5/2}\left(\int_{\R^3\setminus\overline{\B}}|x|^{-8}\,dx\right)^{1/2}
 \leq C\delta^{5/2}.
\]
Since $W_\delta-\widetilde{PW_\delta}$ equals $h_\delta$ in
$\B$ and $W_\delta$ outside, it follows that
\[
 \|W_\delta-\widetilde{PW_\delta}\|_{\dot{H}^1(\R^3)}^2=\delta^3\left(\int_{\B}|\nabla H_D|^2\,dx+
                 \int_{\R^3\setminus\overline{\B}}|\nabla F_D|^2\,dx
                     \right)+O(\delta^4).
\]
The first integral is $4\pi|D|^2/3$. For the second, Green's
formula on $\{1<|x|<R\}$ has an outer boundary term of order
$R^{-3}$. Letting $R\to\infty$ and using
$-\partial_rF_D(\theta)=2D\cdot\theta$ on $\partial\B$, we obtain
\[
 \int_{\R^3\setminus\overline{\B}}|\nabla F_D|^2\,dx
 =2\int_{\partial\B}(D\cdot\theta)^2\,dS(\theta)
 =\frac{8\pi}{3}|D|^2.\qedhere
\]
\end{proof}

We next evaluate the energy functional associated with
\eqref{eq:BN},
\begin{equation}\label{sym:energy-functional}
 J_\varepsilon(v):=\frac12\int_{\B}|\nabla v|^2\,dx
 -\frac{\varepsilon}{2}\int_{\B}v^2\,dx
 -\frac16\int_{\B}v^6\,dx,\qquad v\in H^1_0(\B).
\end{equation}
We equip $H^{-1}(\B)=(H^1_0(\B))^*$ with the norm dual to
the Dirichlet norm. The expansion below gives the leading
dependence of the energy on $\delta$, while the residual
estimate will be used to construct the correction.

\begin{proposition}\label{sym:energy}
For $0<\delta\leq1$ and $0\leq\varepsilon\leq1$, we have
\begin{align}
 J_\varepsilon(PW_\delta)
 &=E_W+2\pi|D|^2\delta^3-\frac{\varepsilon}{2}M\delta^2
 +O(\delta^4+\varepsilon\delta^3),
 \label{sym:projenergy}\\
 \|J_\varepsilon'(PW_\delta)\|_{H^{-1}(\B)}
 &\leq C\bigl(\delta^2+\varepsilon\delta^{3/2}\bigr),
 \label{sym:residual}
\end{align}
where $E_W$ and $M$ are defined in \eqref{sym:geom-energy}.
\end{proposition}

\begin{proof}
We first compute $J_0(PW_\delta)$. By scaling and
\eqref{sym:geom-energy},
$\|W_\delta\|_{\dot{H}^1(\R^3)}^2=\int_{\R^3}W_\delta^6\,dx=3E_W$.
The orthogonality in \eqref{sym:perpproj} and \eqref{eq:Yamabe}
applied to $W_\delta$ give
\begin{equation}\label{sym:Tcross}
 \begin{aligned}
 \|PW_\delta\|_{H^1_0(\B)}^2
 &=3E_W-\|W_\delta-\widetilde{PW_\delta}\|_{\dot{H}^1(\R^3)}^2,\\
 \|W_\delta-\widetilde{PW_\delta}\|_{\dot{H}^1(\R^3)}^2
 &=\int_{\B}W_\delta^5h_\delta\,dx+
 \int_{\R^3\setminus\overline{\B}}W_\delta^6\,dx.
 \end{aligned}
\end{equation}
Since $|F_D(x)|\leq |D||x|^{-2}$, \eqref{sym:outscaled} gives
\[
 0\leq\int_{\R^3\setminus\overline{\B}}W_\delta^6\,dx
 \leq C\delta^9\int_{\R^3\setminus\overline{\B}}|x|^{-12}\,dx
 \leq C\delta^9.
\]
Moreover, $W\in L^4(\R^3)$ and
$\int_{\B}|W_\delta|^4\,dx\leq\delta\|W\|_{L^4(\R^3)}^4$.
Together with \eqref{sym:h-sup}, this shows that the terms
containing at least two factors of $h_\delta$ in the expansion
of $(W_\delta-h_\delta)^6$ contribute $O(\delta^4)$ after
integration. Thus, using \eqref{sym:Tcross} and Lemma~\ref{sym:projcost},
\[
 \int_{\B}(PW_\delta)^6\,dx
 =\int_{\B}W_\delta^6\,dx-6\int_{\B}W_\delta^5h_\delta\,dx
 +O(\delta^4)=3E_W-24\pi|D|^2\delta^3+O(\delta^4).
\]
Combining this with the first identity in \eqref{sym:Tcross}
and Lemma~\ref{sym:projcost}, we obtain
\[
 J_0(PW_\delta)=E_W+2\pi|D|^2\delta^3+O(\delta^4).
\]

\noindent To include the linear term, we estimate the $L^2(\B)$ norm of $PW_\delta$.
Scaling and the decay in Lemma~\ref{lem:geom-decay} give
\[
 \int_{\B}W_\delta^2\,dx
 =\delta^2\left(M-\int_{\{|y|>1/\delta\}}W(y)^2\,dy\right)
 =\delta^2M+O(\delta^3).
\]
The same decay gives
$|W_\delta(x)|\leq C\delta^{3/2}(\delta+|x|)^{-2}$ and hence
$\|W_\delta\|_{L^1(\B)}\leq C\delta^{3/2}$. Using
\eqref{sym:h-sup}, we therefore have
\[
 \left|\int_{\B}((PW_\delta)^2-W_\delta^2)\,dx\right|
 \leq2\|h_\delta\|_{L^\infty(\B)}\|W_\delta\|_{L^1(\B)}
 +\|h_\delta\|_{L^2(\B)}^2\leq C\delta^3.
\]
Thus $\int_{\B}(PW_\delta)^2\,dx=\delta^2M+O(\delta^3)$,
which proves \eqref{sym:projenergy}.

It remains to prove \eqref{sym:residual}. By \eqref{sym:defP},
for every $v\in H^1_0(\B)$,
\[
 J_\varepsilon'(PW_\delta)[v]
 =\int_{\B}(W_\delta^5-(PW_\delta)^5-\varepsilon PW_\delta)v\,dx.
\]
Scaling gives
$\|W_\delta\|_{L^{24/5}(\B)}^4
\leq\delta^{1/2}\|W\|_{L^{24/5}(\R^3)}^4$. Expanding the
difference of fifth powers and using \eqref{sym:h-sup}, we get
\[
 \|W_\delta^5-(PW_\delta)^5\|_{L^{6/5}(\B)}
 \leq C\left(\|h_\delta\|_{L^\infty(\B)}
 \|W_\delta\|_{L^{24/5}(\B)}^4
 +\|h_\delta\|_{L^\infty(\B)}^5\right)\leq C\delta^2.
\]
Also, the bound $|W_\delta(x)|\leq C\delta^{3/2}|x|^{-2}$,
the integrability of $|x|^{-2}$ in $L^{6/5}(\B)$, and
\eqref{sym:h-sup} imply
$\|PW_\delta\|_{L^{6/5}(\B)}\leq C\delta^{3/2}$.
H\"older's inequality and the embedding
$H^1_0(\B)\hookrightarrow L^6(\B)$ now yield
\eqref{sym:residual}.
\end{proof}

\section{The Lyapunov--Schmidt reduction. Proof of Theorem~\ref{thm:main}.}\label{sym:linear}\label{sec:finish}

In this section we prove Theorem~\ref{thm:main} by performing a
Lyapunov--Schmidt reduction around $PW_\delta$. Using the kernel
characterization in Proposition~\ref{prop:restricted-kernel},
we first solve the projected equation in the orthogonal complement
of the projected dilation field. This leaves a scalar equation
for the scale $\delta$, which we solve by minimizing the reduced
energy. The estimates for the projection and the correction then
yield concentration, while the symmetries give the assertion
about the nodal set.

The two leading corrections in \eqref{sym:projenergy} balance when
$\delta$ is of order $\varepsilon$. We therefore fix a compact
interval $I=[a,b]\subset(0,\infty)$ and set $\delta=\varepsilon d$,
with $d\in I$. The estimates for the reduction are uniform
for $d\in I$.

Let $i^*:L^{6/5}(\B)\to H^1_0(\B)$ denote the inverse of
$-\Delta$ with homogeneous Dirichlet boundary condition, so that
\[
 (i^*f,h)_{H^1_0(\B)}=\int_{\B}fh\,dx
 \qquad\text{for every }h\in H^1_0(\B).
\]
The Sobolev inequality gives
$\|i^*f\|_{H^1_0(\B)}\leq C\|f\|_{L^{6/5}(\B)}$,
and uniqueness shows that $i^*$ preserves the symmetries
\eqref{eq:euclidean-sym}. Thus, for every $v \in \mathcal{H}_0^1(\B)$, the gradient of the energy $ G_\varepsilon(v):=v-i^*(\varepsilon v+v^5)$ belongs to $ \mathcal{H}_0^1(\B)$ and satisfies 
\begin{equation}\label{sym:gradient}
 (G_\varepsilon(v),h)_{H^1_0(\B)}=J_\varepsilon'(v)[h] \qquad \textup{for all } h \in H_0^1(\B).
\end{equation}
Here $J_\varepsilon$ is the energy functional defined in
\eqref{sym:energy-functional}.

To describe the dependence on the scale, write
\[
 \mathcal T_\delta f(x):=\delta^{-1/2}f(x/\delta),\qquad
 \Lambda f(x):=\frac12 f(x)+x\cdot\nabla f(x),\qquad
 Z_\delta:=\mathcal T_\delta Z,
\]
where $Z$ is the dilation field in
Proposition~\ref{prop:restricted-kernel}. In particular,
$\Lambda W=Z$, and differentiating \eqref{eq:Yamabe} along the
dilations $W_\delta$ gives
\begin{equation}\label{sym:scaled-jacobi}
 -\Delta Z_\delta=5W_\delta^4Z_\delta\quad\text{in }\R^3.
\end{equation}
The stereographic formula \eqref{sym:geom-stereo} and
\eqref{sym:geom-decay} give
$\partial^\alpha W(x)=O(|x|^{-2-|\alpha|})$ for $|\alpha|\leq3$
as $|x|\to\infty$. Hence $\Lambda Z\in\dot{\mathcal{H}}^1(\R^3)$,
and the identities
\[
 \delta\,\partial_\delta\mathcal T_\delta W=-\mathcal T_\delta Z,
 \qquad
 \delta\,\partial_\delta\mathcal T_\delta Z=-\mathcal T_\delta\Lambda Z
\]
hold in $\dot{H}^1(\R^3)$ by dominated convergence.
For fixed $\varepsilon$, the relation $\delta=\varepsilon d$ gives
$d\,\partial_d=\delta\,\partial_\delta$. Also, since $P$ is bounded,
linear and independent of $d$, it commutes with differentiation
in this parameter. Its contraction property in \eqref{sym:perpproj}
and the isometry of $\mathcal T_\delta$ therefore yield
\begin{equation}\label{sym:dk}
 \begin{aligned}
 d\,\partial_d(PW_\delta)&=-PZ_\delta,\\
 \|d\,\partial_d(PZ_\delta)\|_{H^1_0(\B)}
 &=\|P\mathcal T_\delta\Lambda Z\|_{H^1_0(\B)}
 \leq\|\mathcal T_\delta\Lambda Z\|_{\dot{H}^1(\R^3)}
 =\|\Lambda Z\|_{\dot{H}^1(\R^3)}.
 \end{aligned}
\end{equation}

We will also use that the Dirichlet projection disappears in
the limit after rescaling. More precisely, for every
$f\in\dot{H}^1(\R^3)$,
\begin{equation}\label{sym:projlimit}
 \|\mathcal T_\delta^{-1}\widetilde{P\mathcal T_\delta f}-f\|_{\dot{H}^1(\R^3)}
 \longrightarrow0\qquad\text{as }\delta\downarrow0.
\end{equation}
Indeed, $f\mapsto\widetilde{Pf}$ is an orthogonal projection
by \eqref{sym:perpproj}. Conjugating this map by the isometry
$\mathcal T_\delta$ gives the orthogonal projection onto the
zero extensions of $H^1_0(B_{1/\delta})$, since
$\mathcal T_\delta^{-1}g(x)=\delta^{1/2}g(\delta x)$.
For any $\psi\in C_c^\infty(\R^3)$, its support is contained in
$B_{1/\delta}$ for all sufficiently small $\delta$. The minimizing
property of the orthogonal projection then gives
\[
 \|\mathcal T_\delta^{-1}\widetilde{P\mathcal T_\delta f}-f\|_{\dot{H}^1(\R^3)}
 \leq\|\psi-f\|_{\dot{H}^1(\R^3)}.
\]
Since $C_c^\infty(\R^3)$ is dense in $\dot{H}^1(\R^3)$,
this proves \eqref{sym:projlimit}. Applying this to
$W$ and $Z$, and using the Sobolev inequality, gives
\[
 \mathcal T_\delta^{-1}\widetilde{PW_\delta}\longrightarrow W,
 \qquad \mathcal T_\delta^{-1}\widetilde{PZ_\delta}\longrightarrow Z
 \quad\text{in }\dot{H}^1(\R^3)\text{ and }L^6(\R^3).
\]
Thus, since zero extension and $\mathcal T_\delta^{-1}$ preserve the
Dirichlet norm, it follows that
\begin{equation}\label{sym:projZnorm}
 \|PZ_\delta\|_{H^1_0(\B)}
 =\|\mathcal T_\delta^{-1}\widetilde{PZ_\delta}\|_{\dot{H}^1(\R^3)}
 \longrightarrow\|Z\|_{\dot{H}^1(\R^3)}>0.
\end{equation}

For small $\delta$, let $\mathcal{H}_\delta$ be the orthogonal complement
of $PZ_\delta$ in $\mathcal{H}^1_0(\B)$, with its inherited
$H^1_0(\B)$ norm, and let $\Pi_\delta$ be the corresponding
orthogonal projection:
\[
 \mathcal{H}_\delta:=\{h\in\mathcal{H}^1_0(\B):(h,PZ_\delta)_{H^1_0(\B)}=0\},
 \qquad
 \Pi_\delta h:=h-\frac{(h,PZ_\delta)_{H^1_0(\B)}}{\|PZ_\delta\|_{H^1_0(\B)}^2}PZ_\delta.
\]
The linearized operator and its projection onto $\mathcal{H}_\delta$ are
\begin{equation}\label{sym:linearized-operators}
 \begin{gathered}
 A_{\varepsilon,\delta}h:=G_\varepsilon'(PW_\delta)h
 =h-i^*((\varepsilon+5(PW_\delta)^4)h),\\
 L_{\varepsilon,\delta}:\mathcal{H}_\delta\to \mathcal{H}_\delta,\qquad
 L_{\varepsilon,\delta}h:=\Pi_\delta(A_{\varepsilon,\delta}h).
 \end{gathered}
\end{equation}
They are self-adjoint on $\mathcal{H}^1_0(\B)$ and $\mathcal{H}_\delta$,
respectively. The kernel characterization in
Proposition~\ref{prop:restricted-kernel} gives the following
uniform inverse estimate.

\begin{lemma}\label{sym:inverse}
There are $\varepsilon_0>0$ and $C>0$ such that, for
$0<\varepsilon<\varepsilon_0$ and $d\in I$, the operator
$L_{\varepsilon,\delta}:\mathcal{H}_\delta\to \mathcal{H}_\delta$ is bijective and
satisfies
\[
 \|L_{\varepsilon,\delta}^{-1}f\|_{H^1_0(\B)}
 \leq C\|f\|_{H^1_0(\B)}\qquad\textup{for }f\in \mathcal{H}_\delta.
\]
\end{lemma}

\begin{proof}
We first check that $PZ_\delta$ is an approximate kernel
element. Equations~\eqref{sym:scaled-jacobi} and \eqref{sym:defP} give
$PZ_\delta=i^*(5W_\delta^4Z_\delta)$, and hence
\[
 A_{\varepsilon,\delta}PZ_\delta
 =i^*\bigl(5(W_\delta^4Z_\delta-(PW_\delta)^4PZ_\delta)
              -\varepsilon PZ_\delta\bigr).
\]
By \eqref{sym:projlimit}, the Sobolev inequality and the
invariance of the $L^6(\R^3)$ norm under $\mathcal T_\delta$, we have
\[
 \|W_\delta-\widetilde{PW_\delta}\|_{L^6(\R^3)}
 +\|Z_\delta-\widetilde{PZ_\delta}\|_{L^6(\R^3)}=o(1).
\]
Moreover, the convergence established after \eqref{sym:projlimit}
and the same invariance imply that $W_\delta$, $PW_\delta$,
$Z_\delta$ and $PZ_\delta$ are uniformly bounded in $L^6(\B)$. Thus, using
$|a^4-b^4|\leq C(|a|^3+|b|^3)|a-b|$ and H\"older's inequality,
we obtain that
\[
 \|W_\delta^4Z_\delta-(PW_\delta)^4PZ_\delta\|_{L^{6/5}(\B)}
 \leq C\bigl(\|Z_\delta-PZ_\delta\|_{L^6(\B)}
             +\|W_\delta-PW_\delta\|_{L^6(\B)}\bigr)=o(1).
\]
Likewise, since $\|PZ_\delta\|_{H^1_0(\B)}$ is bounded by
$\|Z\|_{\dot{H}^1(\R^3)}$ in view of \eqref{sym:perpproj} and
the isometry of $\mathcal T_\delta$, we conclude that
\begin{equation}\label{sym:approxjac}
 \|A_{\varepsilon,\delta}PZ_\delta\|_{H^1_0(\B)}=o(1).
\end{equation}

Suppose now that the uniform lower bound fails. Then there
are $\varepsilon_n\downarrow0$, $d_n\in I$ and
$h_n\in \mathcal{H}_{\delta_n}$, with $\delta_n=\varepsilon_n d_n$, such that
\begin{equation}\label{sym:inverse-sequence}
 \|h_n\|_{H^1_0(\B)}=1,\qquad
 \|L_{\varepsilon_n,\delta_n}h_n\|_{H^1_0(\B)}\longrightarrow0.
\end{equation}
Writing $A_n=A_{\varepsilon_n,\delta_n}$, self-adjointness
and \eqref{sym:approxjac} yield
\[
 (A_nh_n,PZ_{\delta_n})_{H^1_0(\B)}
 =(h_n,A_nPZ_{\delta_n})_{H^1_0(\B)}=o(1).
\]
By the definitions of $L_{\varepsilon_n,\delta_n}$ and
$\Pi_{\delta_n}$, we have
\[
 A_nh_n=L_{\varepsilon_n,\delta_n}h_n
 +\frac{(A_nh_n,PZ_{\delta_n})_{H^1_0(\B)}}{\|PZ_{\delta_n}\|_{H^1_0(\B)}^2}PZ_{\delta_n}.
\]
Since $\|PZ_{\delta_n}\|_{H^1_0(\B)}\to\|Z\|_{\dot{H}^1(\R^3)}>0$,
the preceding estimates give
\[
 \|A_nh_n\|_{H^1_0(\B)}
 \leq\|L_{\varepsilon_n,\delta_n}h_n\|_{H^1_0(\B)}
 +\frac{|(A_nh_n,PZ_{\delta_n})_{H^1_0(\B)}|}{\|PZ_{\delta_n}\|_{H^1_0(\B)}}=o(1).
\]

Set $\widehat h_n=\mathcal T_{\delta_n}^{-1}\widetilde h_n$
and $\widehat{PW}_n=\mathcal T_{\delta_n}^{-1}\widetilde{PW_{\delta_n}}$.
After passing to a subsequence,
$\widehat h_n\rightharpoonup h$ in $\dot{H}^1(\R^3)$ and
$\widehat h_n\to h$ in $L^2(B_R(0))$ for every $R>0$.
The limit has the prescribed symmetries. For any
$\psi\in C_c^\infty(\R^3)$, the function
$\mathcal T_{\delta_n}\psi$ belongs to $H^1_0(\B)$ for large
$n$. Testing the full residual $A_nh_n$ against this function
and rescaling, we obtain
\[
 \int_{\R^3}\nabla\widehat h_n\cdot\nabla\psi\,dy
 -5\int_{\R^3}(\widehat{PW}_n)^4\widehat h_n\psi\,dy
 -\varepsilon_n\delta_n^2\int_{\R^3}\widehat h_n\psi\,dy=o(1).
\]
Since $(\widehat{PW}_n)^4\to W^4$ in $L^{3/2}(\R^3)$,
passing to the limit gives $-\Delta h=5W^4h$ in $\R^3$.
Moreover, \eqref{sym:projlimit} and
$\|\widehat h_n\|_{\dot{H}^1(\R^3)}=1$ give
\[
 \left|(\widehat h_n,Z-\mathcal T_{\delta_n}^{-1}\widetilde{PZ_{\delta_n}})_{\dot{H}^1(\R^3)}\right|
 \leq\|Z-\mathcal T_{\delta_n}^{-1}\widetilde{PZ_{\delta_n}}\|_{\dot{H}^1(\R^3)}\longrightarrow0.
\]
Since zero extension and dilation preserve the Dirichlet inner
product, the orthogonality of $h_n$ to $PZ_{\delta_n}$ and the
weak convergence of $\widehat h_n$ then yield
\[
 (h,Z)_{\dot{H}^1(\R^3)}
 =\lim_{n\to\infty}(\widehat h_n,Z)_{\dot{H}^1(\R^3)}
 =\lim_{n\to\infty}(h_n,PZ_{\delta_n})_{H^1_0(\B)}=0.
\]
Thus $h\in\mathcal K_W$ and $h$ is orthogonal to $Z$, so
Proposition~\ref{prop:restricted-kernel} gives $h=0$.

To conclude, we use local convergence and the decay of the
potential. The Sobolev inequality gives
$\|\widehat h_n\|_{L^6(\R^3)}\leq C\|\widehat h_n\|_{\dot{H}^1(\R^3)}=C$.
For each $R>0$,
\[
 \int_{\R^3}W^4\widehat h_n^2\,dy
 \leq\|W\|_{L^\infty(B_R(0))}^4\|\widehat h_n\|_{L^2(B_R(0))}^2
 +\|W\|_{L^6(\R^3\setminus B_R(0))}^4\|\widehat h_n\|_{L^6(\R^3)}^2.
\]
For fixed $R$, the first term tends to zero because
$\widehat h_n\to0$ in $L^2(B_R(0))$. Since $W\in L^6(\R^3)$,
the second term can be made arbitrarily small, uniformly in $n$,
by taking $R$ large. Thus, letting first $n\to\infty$ and then
$R\to\infty$, we obtain that the integral tends to zero.
Moreover, H\"older's inequality gives
\[
 \left|\int_{\R^3}\bigl((\widehat{PW}_n)^4-W^4\bigr)\widehat h_n^2\,dy\right|
 \leq\|(\widehat{PW}_n)^4-W^4\|_{L^{3/2}(\R^3)}
       \|\widehat h_n\|_{L^6(\R^3)}^2=o(1),
\]
so the same limit holds with $W^4$ replaced by
$(\widehat{PW}_n)^4$. Also, by Poincar\'e's inequality and
\eqref{sym:inverse-sequence},
\[
 0\leq\varepsilon_n\int_{\B}h_n^2\,dx
 \leq C\varepsilon_n\|h_n\|_{H^1_0(\B)}^2=C\varepsilon_n=o(1).
\]
Testing $A_nh_n$ against $h_n$ now yields the contradiction
\[
 o(1)=(A_nh_n,h_n)_{H^1_0(\B)}
 =1-5\int_{\R^3}(\widehat{PW}_n)^4\widehat h_n^2\,dy
      -\varepsilon_n\int_{\B}h_n^2\,dx=1+o(1).
\]
This proves a uniform lower bound for $L_{\varepsilon,\delta}$,
which implies that it is injective and has closed range.
By self-adjointness, the orthogonal complement of its range
is its kernel, so the range is also dense and hence equals $\mathcal{H}_\delta$.
\end{proof}

We can now solve the nonlinear equation in $\mathcal{H}_\delta$. The
residual estimate from Section~\ref{sym:sec-energy} and the
uniform inverse above give a correction of order $\varepsilon^2$.

\begin{proposition}\label{sym:correct}
For all sufficiently small $\varepsilon>0$ and every $d\in I$,
there is a correction $\phi_{\varepsilon,d}\in \mathcal{H}_\delta$ satisfying
\begin{equation}\label{sym:projected-equation}
 \Pi_\delta G_\varepsilon(PW_\delta+\phi_{\varepsilon,d})=0,
 \qquad
 \|\phi_{\varepsilon,d}\|_{H^1_0(\B)}\leq C\varepsilon^2.
\end{equation}
It is unique among the corrections with sufficiently small
$H^1_0(\B)$ norm. Moreover, for fixed $\varepsilon>0$, the map
$d\mapsto\phi_{\varepsilon,d}$ belongs to
$C^1(I,\mathcal{H}^1_0(\B))$.
\end{proposition}

\begin{proof}
Set $R_{\varepsilon,\delta}:=G_\varepsilon(PW_\delta)$ and define
$N_\delta:\mathcal{H}^1_0(\B)\to\mathcal{H}^1_0(\B)$ by
\[
 N_\delta(\phi):=i^*((PW_\delta+\phi)^5-(PW_\delta)^5-5(PW_\delta)^4\phi).
\]
By \eqref{sym:residual},
$\|R_{\varepsilon,\delta}\|_{H^1_0(\B)}\leq C\varepsilon^2$.
Also, the Sobolev inequality, \eqref{sym:perpproj} and scaling give
\[
 \|PW_\delta\|_{L^6(\B)}\leq C\|PW_\delta\|_{H^1_0(\B)}
 \leq C\|W_\delta\|_{\dot{H}^1(\R^3)}
 =C\|W\|_{\dot{H}^1(\R^3)}.
\]
Thus, H\"older's inequality gives, for
$\phi,\psi\in\mathcal{H}^1_0(\B)$ with
$\|\phi\|_{H^1_0(\B)},\|\psi\|_{H^1_0(\B)}\leq r\leq1$,
\begin{equation}\label{sym:nonlinear-estimates}
 \|N_\delta(\phi)\|_{H^1_0(\B)}\leq C\|\phi\|_{H^1_0(\B)}^2,
 \qquad
 \|N_\delta(\phi)-N_\delta(\psi)\|_{H^1_0(\B)}
 \leq Cr\|\phi-\psi\|_{H^1_0(\B)}.
\end{equation}
Since
\[
 G_\varepsilon(PW_\delta+\phi)
 =R_{\varepsilon,\delta}+A_{\varepsilon,\delta}\phi-N_\delta(\phi),
\]
the projected equation for $\phi\in \mathcal{H}_\delta$ is equivalent to
$\phi=\mathcal Q_{\varepsilon,\delta}(\phi)$, where
\[
 \mathcal Q_{\varepsilon,\delta}:\mathcal{H}_\delta\to \mathcal{H}_\delta,\qquad
 \mathcal Q_{\varepsilon,\delta}(\phi)
 :=L_{\varepsilon,\delta}^{-1}\Pi_\delta
       \bigl(N_\delta(\phi)-R_{\varepsilon,\delta}\bigr).
\]
For $0<r\leq1$, set
\[
 \mathcal B_{\delta,r}:=\{\phi\in \mathcal{H}_\delta:\|\phi\|_{H^1_0(\B)}\leq r\}.
\]
Lemma~\ref{sym:inverse}, the residual estimate \eqref{sym:residual},
the bounds \eqref{sym:nonlinear-estimates} and the contraction
property of $\Pi_\delta$ give
\[
 \|\mathcal Q_{\varepsilon,\delta}(0)\|_{H^1_0(\B)}\leq C\varepsilon^2,
 \qquad
 \|\mathcal Q_{\varepsilon,\delta}(\phi)-\mathcal Q_{\varepsilon,\delta}(\psi)\|_{H^1_0(\B)}
 \leq Cr\|\phi-\psi\|_{H^1_0(\B)}
\]
for $\phi,\psi\in\mathcal B_{\delta,r}$, with $C$ independent of
$\varepsilon$ and $d\in I$. Choose $0<r\leq1$ and then
$\varepsilon>0$ sufficiently small so that
\[
 Cr\leq\frac12,\qquad C\varepsilon^2\leq\frac r2.
\]
For every $\phi\in\mathcal B_{\delta,r}$, we then have
\[
 \|\mathcal Q_{\varepsilon,\delta}(\phi)\|_{H^1_0(\B)}
 \leq\frac12\|\phi\|_{H^1_0(\B)}+C\varepsilon^2\leq r.
\]
Hence $\mathcal Q_{\varepsilon,\delta}$ is a contraction of
$\mathcal B_{\delta,r}$ into itself. Its unique fixed point
satisfies
\begin{equation}\label{sym:correction-bound}
 \|\phi_{\varepsilon,d}\|_{H^1_0(\B)}
 \leq2\|\mathcal Q_{\varepsilon,\delta}(0)\|_{H^1_0(\B)}
 \leq2C\varepsilon^2.
\end{equation}

Since $\mathcal{H}_\delta$ depends on $d$, we prove $C^1$ dependence in
the fixed space $\mathcal{H}^1_0(\B)$. The projected equation
\eqref{sym:projected-equation} leaves a residual in the direction
$PZ_\delta$. We introduce its coefficient $\mu$ as an unknown
and impose orthogonality as a second equation. For fixed
$\varepsilon>0$, consider the map from
$(0,\infty)\times\mathcal{H}^1_0(\B)\times\R$ to
$\mathcal{H}^1_0(\B)\times\R$ given by
\begin{equation}\label{sym:augmented-map}
 (d,\phi,\mu)\longmapsto
 \bigl(G_\varepsilon(PW_\delta+\phi)-\mu PZ_\delta,
               (\phi,PZ_\delta)_{H^1_0(\B)}\bigr).
\end{equation}
It is $C^1$ by \eqref{sym:dk} and the polynomial form of the
nonlinearity. For $d\in I$ and $\phi=\phi_{\varepsilon,d}$, the projected
equation and orthogonality show that this map vanishes at
$(d,\phi,\mu)$ with
\[
 \mu=\frac{(G_\varepsilon(PW_\delta+\phi),PZ_\delta)_{H^1_0(\B)}}{\|PZ_\delta\|_{H^1_0(\B)}^2}.
\]
We apply the implicit function theorem by inverting the derivative
of \eqref{sym:augmented-map} with respect to $(\phi,\mu)$.
Writing $A^\phi:=G_\varepsilon'(PW_\delta+\phi)$, this derivative is
\[
 \mathcal{H}^1_0(\B)\times\R\longrightarrow\mathcal{H}^1_0(\B)\times\R,\qquad
 (h,t)\longmapsto
 \bigl(A^\phi h-tPZ_\delta,(h,PZ_\delta)_{H^1_0(\B)}\bigr).
\]
By \eqref{sym:correction-bound}, the uniform $H^1_0(\B)$ bound
in \eqref{sym:Tcross}, and the Sobolev and H\"older inequalities,
we have
\[
 \|A^\phi-A_{\varepsilon,\delta}\|_{\mathcal{H}^1_0(\B)\to\mathcal{H}^1_0(\B)}
 \leq C\|(PW_\delta+\phi)^4-(PW_\delta)^4\|_{L^{3/2}(\B)}
 \leq C\varepsilon^2.
\]
To determine the component of $h$ in $\mathcal{H}_\delta$, we consider
the projected operator
\[
 B^\phi:\mathcal{H}_\delta\to \mathcal{H}_\delta,\qquad B^\phi h:=\Pi_\delta(A^\phi h).
\]
The definitions of $L_{\varepsilon,\delta}$ in \eqref{sym:linearized-operators}
and of $B^\phi$, the contraction property of $\Pi_\delta$ and the preceding
estimate give
\[
 \|L_{\varepsilon,\delta}-B^\phi\|_{\mathcal{H}_\delta\to \mathcal{H}_\delta}
 \leq\|A_{\varepsilon,\delta}-A^\phi\|_{\mathcal{H}^1_0(\B)\to\mathcal{H}^1_0(\B)}
 \leq C\varepsilon^2.
\]
Together with Lemma~\ref{sym:inverse}, this yields, for sufficiently small $\varepsilon$,
\[
 \|L_{\varepsilon,\delta}^{-1}(L_{\varepsilon,\delta}-B^\phi)\|_{\mathcal{H}_\delta\to \mathcal{H}_\delta}
 \leq C\varepsilon^2<\frac12.
\]
The factorization
\[
 B^\phi=L_{\varepsilon,\delta}\bigl(\mathrm{Id}_{\mathcal{H}_\delta}
       -L_{\varepsilon,\delta}^{-1}(L_{\varepsilon,\delta}-B^\phi)\bigr)
\]
therefore gives the inverse through the Neumann series
\[
 (B^\phi)^{-1}=\sum_{m=0}^{\infty}
 \bigl[L_{\varepsilon,\delta}^{-1}(L_{\varepsilon,\delta}-B^\phi)\bigr]^m
 L_{\varepsilon,\delta}^{-1},
\]
which converges in operator norm. To invert the derivative of
\eqref{sym:augmented-map}, given
$(f,s)\in\mathcal{H}^1_0(\B)\times\R$, we solve
\[
 A^\phi h-tPZ_\delta=f,\qquad (h,PZ_\delta)_{H^1_0(\B)}=s.
\]
Write $h=h_\perp+cPZ_\delta$, with $h_\perp\in \mathcal{H}_\delta$.
The second equation determines $c$, while applying $\Pi_\delta$
to the first gives $B^\phi h_\perp=\Pi_\delta(f-cA^\phi PZ_\delta)$.
This determines $h_\perp$, and the component along $PZ_\delta$
determines $t$. Explicitly,
\[
 c=\frac{s}{\|PZ_\delta\|_{H^1_0(\B)}^2},\qquad
 h_\perp=(B^\phi)^{-1}\Pi_\delta\bigl(f-cA^\phi PZ_\delta\bigr),\qquad
 t=\frac{(A^\phi h-f,PZ_\delta)_{H^1_0(\B)}}{\|PZ_\delta\|_{H^1_0(\B)}^2}.
\]
These formulas show that the derivative of \eqref{sym:augmented-map}
with respect to $(\phi,\mu)$ is an isomorphism. The implicit function
theorem therefore gives local $C^1$ branches of zeros of \eqref{sym:augmented-map}.
For small $\varepsilon$, \eqref{sym:correction-bound} and continuity
keep their $\phi$ components in $\mathcal B_{\delta,r}$ locally;
its orthogonality condition is enforced by \eqref{sym:augmented-map}.
Uniqueness therefore identifies them with $\phi_{\varepsilon,d}$,
proving $C^1$ dependence for $d\in(a,b)$. The same argument applies
after slightly decreasing $a$ and increasing $b$, so it also
covers the endpoints of $I$.
\end{proof}

It remains to solve the equation in the direction of
$PZ_\delta$. For this purpose, define the reduced energy
\[
 \mathcal J_\varepsilon(d):=J_\varepsilon(PW_\delta+\phi_{\varepsilon,d}).
\]
For each fixed $\varepsilon>0$, this function is $C^1$ and
satisfies, uniformly for $d\in I$,
\begin{equation}\label{sym:correctedenergy}
 \mathcal J_\varepsilon(d)=J_\varepsilon(PW_\delta)+O(\varepsilon^4).
\end{equation}
Indeed, write $\phi=\phi_{\varepsilon,d}$. The second
derivative of $J_\varepsilon$ is uniformly bounded on bounded
subsets of $H^1_0(\B)$, so Taylor's formula,
\eqref{sym:residual} and Proposition~\ref{sym:correct} give
\[
 |\mathcal J_\varepsilon(d)-J_\varepsilon(PW_\delta)|
 \leq\|G_\varepsilon(PW_\delta)\|_{H^1_0(\B)}\|\phi\|_{H^1_0(\B)}
       +C\|\phi\|_{H^1_0(\B)}^2\leq C\varepsilon^4.
\]

The projected equation \eqref{sym:projected-equation} gives
$G_\varepsilon(PW_\delta+\phi)=\mu PZ_\delta$ for some
$\mu\in\R$. Differentiating the energy and the orthogonality
condition $(\phi,PZ_\delta)_{H^1_0(\B)}=0$, and using
\eqref{sym:dk}, we obtain
\begin{equation}\label{sym:lift}
 d\,\mathcal J_\varepsilon'(d)
 =\mu(PZ_\delta,d\,\partial_d(PW_\delta+\phi))_{H^1_0(\B)}
 =-\mu\bigl(\|PZ_\delta\|_{H^1_0(\B)}^2
       +(\phi,d\,\partial_d(PZ_\delta))_{H^1_0(\B)}\bigr).
\end{equation}
The second term in parentheses is $O(\varepsilon^2)$ by
\eqref{sym:dk} and Proposition~\ref{sym:correct}, whereas
the first has the positive limit $\|Z\|_{\dot{H}^1(\R^3)}^2$
by \eqref{sym:projZnorm}.
Consequently, a critical point of $\mathcal J_\varepsilon$
forces $\mu=0$ for small $\varepsilon$. At such a point,
$u=PW_\delta+\phi$ satisfies $u=i^*(\varepsilon u+u^5)$ and
therefore solves \eqref{eq:BN}.

The remaining task is therefore to find an interior critical
point of $\mathcal J_\eps$. By \eqref{sym:correctedenergy},
the correction changes the energy by $O(\eps^4)$, whereas
the leading terms depending on $d$ in \eqref{sym:projenergy}
are of order $\eps^3$. This expansion allows us to locate
a minimizer near $d_*$, defined in \eqref{eq:intro-d}. We now choose the
interval $I$ accordingly and complete the proof.

\begin{proof}[Proof of Theorem~\ref{thm:main}]
We take $I=[d_*/2,2d_*]$. Combining \eqref{sym:projenergy}
and \eqref{sym:correctedenergy}, we obtain, uniformly for
$d\in I$,
\begin{equation}\label{eq:finish-energy}
 \left|\mathcal J_\eps(d)-E_W-\eps^3g(d)\right|\leq C\eps^4,
 \qquad g(d):=2\pi|D|^2d^3-\frac12 Md^2.
\end{equation}
The definition of $d_*$ in \eqref{eq:intro-d} gives
\begin{equation}\label{eq:finish-gap}
 g'(d)=6\pi|D|^2d(d-d_*),\qquad
 g(d)-g(d_*)=2\pi|D|^2(d-d_*)^2(d+d_*/2).
\end{equation}
Thus $d_*$ is the unique positive minimizer of $g$. The
second identity also controls how far a minimizer of
$\mathcal J_\eps$ can be from $d_*$.

For small $\eps>0$, let $d_\eps$ be a minimizer of
$\mathcal J_\eps$ on $I$. By \eqref{eq:finish-energy} and
$\mathcal J_\eps(d_\eps)\leq\mathcal J_\eps(d_*)$,
\[
 0\leq g(d_\eps)-g(d_*)\leq2C\eps.
\]
Since $d_\eps+d_*/2\geq d_*$, \eqref{eq:finish-gap} yields
$|d_\eps-d_*|\leq C\sqrt\eps$. In particular, $d_\eps$ is
interior to $I$ for small $\eps$, so the $C^1$ regularity
of $\mathcal J_\eps$ gives $\mathcal J_\eps'(d_\eps)=0$. Set
\begin{equation}\label{eq:finish-u}
 \delta_\eps:=\eps d_\eps,\qquad
 u_\eps:=PW_{\delta_\eps}+\phi_{\eps,d_\eps}.
\end{equation}
By \eqref{sym:lift}, $u_\eps$ is a solution of \eqref{eq:BN}
in $\mathcal{H}^1_0(\B)$, and the estimate for $d_\eps$ proves the first bound in
Theorem~\ref{thm:main}\textup{(i)}.

To prove convergence of the rescaled solution, set
$v_\eps:=\mathcal T_{\delta_\eps}^{-1}\widetilde u_\eps$.
The invariance of the Dirichlet norm under dilation,
Lemma~\ref{sym:projcost} and Proposition~\ref{sym:correct} give
\[
 \|v_\eps-W\|_{\dot{H}^1(\R^3)}
 =\|\widetilde u_\eps-W_{\delta_\eps}\|_{\dot{H}^1(\R^3)}
 \leq\|\phi_{\eps,d_\eps}\|_{H^1_0(\B)}
     +\|\widetilde{PW_{\delta_\eps}}-W_{\delta_\eps}\|_{\dot{H}^1(\R^3)}
 \leq C(\eps^2+\delta_\eps^{3/2})\leq C\eps^{3/2}.
\]
This proves the second bound in Theorem~\ref{thm:main}\textup{(i)}.
In particular, $u_\eps$ is nonzero for small $\eps$ and
takes both signs by \eqref{eq:euclidean-sym}.

The Sobolev inequality also gives $v_\eps\to W$ in
$L^6(\R^3)$, and hence
$(v_\eps^\pm)^6\to(W^\pm)^6$ in $L^1(\R^3)$.
For $\zeta\in C(\overline{\B})$, choose a bounded continuous
extension to $\R^3$. Changing variables and using this
$L^1$ convergence together with dominated convergence,
we obtain
\[
 \int_{\B}\zeta(x)(u_\eps^\pm(x))^6\,dx
 =\int_{\R^3}\zeta(\delta_\eps y)(v_\eps^\pm(y))^6\,dy
 \longrightarrow\zeta(0)\int_{\R^3}(W^\pm(y))^6\,dy.
\]
Since $W(Sy)=-W(y)$ and $S$ preserves volume, the positive
and negative parts have equal sixth-power integrals.
Each is therefore half of $\int_{\R^3}|W|^6\,dy$, proving
Theorem~\ref{thm:main}\textup{(iii)}.

Finally, by the regularity argument in
\cite[Lemma~1.5 and the subsequent discussion, p.~452]{BN},
we have $u_\eps\in C^\infty(\overline{\B})$.
We can now apply Remark~\ref{rem:geom-nodal} to $u_\eps$. Its nodal set
contains the two diameters in Theorem~\ref{thm:main}\textup{(ii)}.
Their four endpoints belong to the closure of the
interior nodal set.
\end{proof}

\section*{Acknowledgements}
A.J.F. and M.M. acknowledge support by the grant
PID2023-149451NA-I00 of MCIN/AEI/\allowbreak 10.13039/\allowbreak 501100011033/FEDER,UE.
A.J.F. is also supported by RYC2024-049142-I, MICINN (Spain). A.P. acknowledges support from the INdAM--GNAMPA project.

\section*{Declaration on the use of AI tools}
The authors used ChatGPT to assist with mathematical arguments
and calculations, the identification of errors and imprecisions, and
the organization, drafting and revision of the manuscript. The authors
take full responsibility for the mathematical results, arguments and
final content of this paper.

\appendix

\section{On the eigenvalue $\Lambda_*$}\label{app:angular}

In this appendix we prove the bounds on the eigenvalue $\Lambda_*$ defined in \eqref{np:vari} used in Lemma~\ref{lem:spec-one-frequency}. The argument
has two parts. We first compare the profile $w$ with explicit
functions. We then use the resulting estimates to place $\Lambda_*$ in $(64,81)$.

We use the variable $t=1-2z$, the functions $p$, $\rho$ and
$\mathcal U$, and the operator $L_\lambda$ introduced in the
proof of Lemma~\ref{lem:spec-one-frequency}. Here and throughout
the appendix, $c=3/16$.
Recall that the potential $\mathcal U$ is even and the reflection
$t\mapsto-t$ transforms the equation for the mode $(m,0)$ into
that for $(0,m)$.
By \cite[Lemma~8.1]{NP}, the supremum is attained by a positive
regular eigenfunction $v_*$ satisfying $L_{\Lambda_*}v_*=0$.
Since the angular eigenvalues are $m^2$, the parameter $\alpha$
in \cite{NP} is $\alpha_*(2)=\sqrt{\Lambda_*}$. In
particular, the following proposition gives $8<\alpha_*(2)<9$,
which is the condition required in
\cite[Remark~8.7]{NP}.

\begin{proposition}\label{prop:analytic-bounds}
The  eigenvalue $\Lambda_*$ defined in \eqref{np:vari} satisfies $64<\Lambda_*<81$.
\end{proposition}

The main step is to obtain bounds for $w$ that are explicit
enough to estimate the quotient in \eqref{np:vari}. We first
construct the inverse of the operator
\[
 Tf:=-(pf')'+cf.
\]

\begin{lemma}\label{env:inverse}
For every $F\in C([0,1])$, the problem
\[
 Tf=F\quad\text{for }0<t<1,\qquad f(0)=0,\qquad
 \lim_{t\uparrow1}p(t)f'(t)=0
\]
has a unique solution $f\in C([0,1])\cap C^2((0,1))$. It is
given by $f=KF$, where
\[
 (KF)(t):=\int_0^1\mathcal G(t,u)F(u)\,du.
\]
The kernel $\mathcal G$ is positive for $0<t\leq1$ and $0<u<1$,
and satisfies
\[
 0\leq\mathcal G(t,u)\leq C\bigl(1+|\log(1-u)|\bigr)
 \qquad\text{for }0\leq t\leq1\text{ and }0<u<1.
\]
\end{lemma}

\begin{proof}
Let $\beta$ be the solution of $T\beta=0$ that is regular at $1$
and satisfies $\beta(1)=1$. It can be constructed from
\[
 \beta(t)=1+c\int_t^1\frac{1}{p(v)}\int_v^1\beta(u)\,du\,dv.
\]
Indeed, the linear integral operator on the right has norm less
than one on $C([0,1])$, because
\[
 c\int_t^1\frac{1-v}{p(v)}\,dv
 =c\log\frac{2}{1+t}\leq c\log2<1.
\]
The Neumann series therefore defines $\beta$ on the whole
interval. All its terms are nonnegative, so $\beta\geq1$.
Differentiating the integral equation and changing variables gives
\[
 \beta'(t)=-\frac{c}{p(t)}\int_t^1\beta(u)\,du
 =-\frac{c}{1+t}\int_0^1\beta\bigl(t+(1-t)s\bigr)\,ds.
\]
The last expression extends continuously to $1$. Repeated
differentiation gives $\beta\in C^\infty([0,1])$ and
$\lim_{t\uparrow1}p(t)\beta'(t)=0$.

To obtain a second solution of the homogeneous equation satisfying
the left boundary condition, we write it as $\beta\eta$.
Since $T\beta=0$, we have
\[
 T(\beta\eta)=-\frac1\beta\bigl(p\beta^2\eta'\bigr)'.
\]
Thus it suffices to impose $p\beta^2\eta'=1$ and $\eta(0)=0$,
which gives the normalization used below.
We therefore define
\[
 \eta(t):=\int_0^t\frac{dv}{p(v)\beta(v)^2}
 \qquad\text{for }0\leq t<1.
\]
The functions $\beta\eta$ and $\beta$ solve the homogeneous
equation and satisfy the left and right boundary conditions,
respectively. Moreover,
\[
 p\bigl((\beta\eta)'\beta-(\beta\eta)\beta'\bigr)=p\beta^2\eta'=1.
\]

For each $u\in(0,1)$, we seek a Green function satisfying
$T\mathcal G(\cdot,u)=\delta_u$, where $\delta_u$ is the Dirac
delta at $u$. On either side of $u$, the function solves the
homogeneous equation. To satisfy the boundary conditions, we take
a multiple of $\beta\eta$ on $[0,u]$ and a multiple of $\beta$ on
$[u,1]$. Continuity at $t=u$ then forces the two branches to have
the form
\[
 \mathcal G(t,u)=C_u\beta(t)\eta(\min\{t,u\})
\]
for some constant $C_u$. To determine it, we integrate the desired
equation over $(u-\varepsilon,u+\varepsilon)$, with $\varepsilon>0$
sufficiently small. Since the Dirac delta has integral one, we obtain
\[
 -\bigl[p(t)\partial_t\mathcal G(t,u)\bigr]_{u-\varepsilon}^{u+\varepsilon}
 +c\int_{u-\varepsilon}^{u+\varepsilon}\mathcal G(t,u)\,dt=1.
\]
The continuity of $\mathcal G(\cdot,u)$ makes the last integral tend
to zero as $\varepsilon\downarrow0$. Thus the left and right
derivatives at $u$ must satisfy
\[
 p(u)\bigl(\lim_{t\uparrow u}\partial_t\mathcal G(t,u)-\lim_{t\downarrow u}\partial_t\mathcal G(t,u)\bigr)
 =C_up(u)\beta(u)\eta'(u)=\frac{C_u}{\beta(u)}=1,
\]
where we used $p\beta^2\eta'=1$. Hence $C_u=\beta(u)$, and we define
\[
 \mathcal G(t,u):=
 \begin{cases}
  \beta(t)\eta(t)\beta(u),&\text{for }0\leq t\leq u,\\
  \beta(t)\beta(u)\eta(u),&\text{for }u\leq t\leq1,
 \end{cases}
 =\beta(t)\beta(u)\eta(\min\{t,u\}).
\]
The kernel is positive for $t,u>0$. Since $\beta\geq1$, we have
\[
 0\leq\eta(\min\{t,u\})\leq\eta(u)
 \leq\int_0^u\frac{dv}{1-v^2}
 =\frac12\log\frac{1+u}{1-u}.
\]
The boundedness of $\beta$ therefore gives
\[
 0\leq\mathcal G(t,u)\leq C\bigl(1+|\log(1-u)|\bigr)
 \qquad\text{for }0\leq t\leq1\text{ and }0<u<1.
\]
Together with pointwise continuity in $t$, this integrable bound
shows by dominated convergence that $KF\in C([0,1])$ for every
$F\in C([0,1])$. The identity $T\mathcal G(\cdot,u)=\delta_u$
gives $T(KF)=F$ and $KF\in C^2((0,1))$, while
$\mathcal G(0,u)=0$ gives $(KF)(0)=0$. Splitting the integral at
$u=t$ and differentiating yields
\[
 p(t)(KF)'(t)=\frac{p(t)\beta'(t)}{\beta(t)}(KF)(t)
 +\frac1{\beta(t)}\int_t^1\beta(u)F(u)\,du.
\]
Both terms tend to zero as $t\uparrow1$, so $KF$ satisfies the
right boundary condition as well.
Uniqueness follows by multiplying $Tf=0$ by $f$ and integrating:
the boundary terms vanish and $\int_0^1(p|f'|^2+cf^2)\,dt=0$.
\end{proof}

The positivity of the kernel allows us to define
\[
 \mathcal F(f)(t):=\frac{K(f^5)(t)}{K(f^5)(1)}
\]
for every $f\in C([0,1])$ positive on $(0,1]$. The next lemma
provides the comparison property needed for the iteration in
Lemma~\ref{env:bounds}.

\begin{lemma}\label{env:quotients}
Let $H,J\in C([0,1])$, with $H$ positive on $(0,1]$. If $J$ is
nondecreasing, then $K(HJ)/KH$ is nondecreasing on $(0,1]$.
The same assertion holds with nonincreasing in place of
nondecreasing.

In particular, let $f,g\in C([0,1])$ be positive on $(0,1]$ and
satisfy $f(1)=g(1)=1$. If $g/f$ is nondecreasing, then
$\mathcal F(g)/\mathcal F(f)$ is nondecreasing on $(0,1]$;
the corresponding assertion holds for nonincreasing quotients.
\end{lemma}

\begin{proof}
Fix $0<t_1<t_2\leq1$. The expression for the kernel in the proof
of Lemma~\ref{env:inverse} gives
\[
 \frac{\mathcal G(t_2,u)}{\mathcal G(t_1,u)}
 =\frac{\beta(t_2)}{\beta(t_1)}
   \frac{\eta(\min\{t_2,u\})}{\eta(\min\{t_1,u\})}.
\]
As a function of $u>0$, the last quotient is constant on
$(0,t_1]$, increasing on $[t_1,t_2]$, and constant on $[t_2,1)$.
Consequently, for $0<u_1<u_2<1$,
\[
 \mathcal D(t_1,t_2;u_1,u_2)
 :=\mathcal G(t_1,u_1)\mathcal G(t_2,u_2)
   -\mathcal G(t_1,u_2)\mathcal G(t_2,u_1)\geq0.
\]
Assume first that $J$ is nondecreasing. By Fubini's theorem,
\[
 K(HJ)(t_2)KH(t_1)-K(HJ)(t_1)KH(t_2)
 =\int_{(0,1)^2}\mathcal D(t_1,t_2;u_1,u_2)H(u_1)H(u_2)J(u_2)\,du_1\,du_2.
\]
We split the square into the triangles $u_1<u_2$ and $u_2<u_1$;
the diagonal has measure zero. Since
$\mathcal D(t_1,t_2;u_2,u_1)=-\mathcal D(t_1,t_2;u_1,u_2)$,
interchanging $u_1$ and $u_2$ in the second triangle gives an
integral over the first triangle with $J(u_2)$ replaced by
$-J(u_1)$. Adding the two contributions, we obtain
\begin{align*}
 &K(HJ)(t_2)KH(t_1)-K(HJ)(t_1)KH(t_2)\\
 &\qquad=\int_{0<u_1<u_2<1}\mathcal D(t_1,t_2;u_1,u_2)
 H(u_1)H(u_2)\bigl(J(u_2)-J(u_1)\bigr)\,du_1\,du_2\geq0.
\end{align*}
The kernel bound justifies the integrations. Division by
$KH(t_1)KH(t_2)>0$ shows that $K(HJ)/KH$ is nondecreasing.
For nonincreasing $J$, the same calculation reverses the sign.
For the assertion about $\mathcal F$, suppose first that $g/f$
is nondecreasing. Since this quotient is positive and equals one
at $1$, it extends continuously to $0$. Taking $H=f^5$ and
$J=(g/f)^5$ therefore shows that $K(g^5)/K(f^5)$ is
nondecreasing. Multiplication by the positive constant
$K(f^5)(1)/K(g^5)(1)$ gives the same property for
$\mathcal F(g)/\mathcal F(f)$. If $g/f$ is nonincreasing,
interchanging $f$ and $g$ proves the assertion.
\end{proof}

We now use these two lemmas to compare the  profile $w$ with
explicit functions and obtain the desired estimates.

\begin{lemma}\label{env:bounds}
Let $w$ be the profile in \eqref{sym:geom-ode}. Then
\[
 \frac{103}{2}<A^4<54.
\]
Moreover, for every $z\in[0,1]$, with $t=1-2z$,
\[
 \frac{103\,t^4}{2(5-4t^2)^2}\leq w(z)^4
     \leq\frac{216\,t^4}{(9-7t^2)^2}.
\]
\end{lemma}

\begin{proof}
By the identity $w(1-z)=-w(z)$, it suffices to work on
$0\leq z\leq1/2$, or equivalently $0\leq t\leq1$. We normalize
the positive part of the profile by setting
\[
 q(t):=\frac{w((1-t)/2)}{A}.
\]
Then $q(0)=0$, $q(1)=1$ and $q'>0$. Equation
\eqref{sym:geom-ode} becomes
\[
 Tq=cA^4q^5,\qquad q(0)=0,\qquad
 \lim_{t\uparrow1}p(t)q'(t)=0.
\]
By Lemma~\ref{env:inverse} and the normalization $q(1)=1$,
\[
 K(q^5)=\frac{q}{cA^4},\qquad K(q^5)(1)=\frac1{cA^4},\qquad
 q=\mathcal F(q).
\]
We will construct two normalized comparison functions and
iterate $\mathcal F$ between them using Lemma~\ref{env:quotients}.
We will repeatedly use the elementary fact that a nondecreasing
quotient equal to one at $1$ is at most one throughout $(0,1]$.

Since $Tq/q^5$ is constant, we seek normalized functions $\psi_-$ and $\psi_+$
for which the corresponding quotients are decreasing and
increasing, respectively. We look for them in the form
\[
\psi(t)=t\sqrt{\frac{P(1)}{P(t^2)}},\qquad
 \phi(t):=\frac{t}{\sqrt{P(t^2)}}.
\]
where $P$ is positive on $[0,1]$. The factor $t$ imposes the zero
at the origin, and the dependence
on $t^2$ makes the function odd. The square root is useful
because the powers of $P$ cancel in $T\phi/\phi^5$. A cubic
polynomial will provide one free coefficient after we match the
first terms of the equation for $q$.

More precisely, write $P(v)=1-\mu v-\nu v^2-av^3$ and expand
\[
 \phi(t)=t+d_3t^3+d_5t^5+O(t^7),\qquad
 d_3=\frac\mu2,\qquad d_5=\frac\nu2+\frac{3\mu^2}{8}.
\]
Substitution into $T\phi(t)$ yields
\[
 T\phi(t)=(2+c-6d_3)t+\bigl((12+c)d_3-20d_5\bigr)t^3+O(t^5).
\]
The right-hand side of the equation for $q$ starts at order
$t^5$. We therefore cancel the terms of orders one and three in
this expansion. With $c=3/16$, this gives
\[
 d_3=\frac{35}{96},\qquad d_5=\frac{455}{2048},\qquad
 \mu=\frac{35}{48},\qquad \nu=\frac{35}{768}.
\]
The remaining coefficient $a$ will control the monotonicity of
the quotient. Thus we consider
\[
 P_a(v):=1-\frac{35}{48}v-\frac{35}{768}v^2-av^3.
\]
For $P=P_a$ and $v=t^2$, differentiation gives
\[
 \frac{T\phi(t)}{\phi(t)^5}=R_a(v)
 :=\frac{(1-v)\{2vP_aP_a''+3(P_a-vP_a')P_a'\}+2(P_a-vP_a')P_a+cP_a^2}{v^2},
\]
where $P_a,P_a',P_a''$ are evaluated at $v$. The cancellations just
imposed make the numerator vanish to order two at $v=0$, so
$R_a$ is a polynomial. Its derivative is
\[
 R_a'(v)=27a-\frac{13475}{147456}
 +\left(\frac{1225}{1572864}-\frac{1855a}{128}\right)v
 -\left(\frac{175a}{2048}+18a^2\right)v^2
 +\frac{35a^2}{4}v^3.
\]
We choose two rational values for which this cubic has opposite
signs on $[0,1]$:
\[
 a_-:=\frac1{300},\qquad a_+:=\frac1{125},\qquad
 P_\pm:=P_{a_\pm},\qquad
 \psi_\pm(t):=t\sqrt{\frac{P_\pm(1)}{P_\pm(t^2)}}.
\]
For $a=a_-$, the coefficients of $v$ and $v^2$ in $R_a'$ are
negative, the constant term is less than $-1/1000$, and the
coefficient of $v^3$ is less than $1/10000$. For $a=a_+$, the
constant term is greater than $124/1000$, the coefficients of
$v$ and $v^2$ are greater than $-116/1000$ and $-2/1000$,
respectively, and the cubic coefficient is positive. Hence
\[
 R_{a_-}'(v)<-\frac1{1000}+\frac1{10000}<0,\qquad
 R_{a_+}'(v)>\frac{124-116-2}{1000}>0
 \qquad\text{for }0\leq v\leq1.
\]
These sign inequalities are the reason for the choices of
$a_-$ and $a_+$. Both $P_\pm$ are decreasing, with
$P_-(1)=4261/19200>0$ and $P_+(1)=20857/96000>0$, so the
comparison functions are smooth and positive on $(0,1]$.
Moreover,
\[
 \frac{T\psi_\pm(t)}{\psi_\pm(t)^5}
 =P_\pm(1)^{-2}R_{a_\pm}(t^2).
\]
The quotient for $\psi_-$ is therefore decreasing, and the
quotient for $\psi_+$ is increasing. We next verify that
$\psi_+/\psi_-$ is nondecreasing, so that Lemma~\ref{env:quotients}
applies to the two comparison functions. This follows from
\[
 P_-'(v)P_+(v)-P_+'(v)P_-(v)
 =\frac{7v^2(2304-1120v-35v^2)}{1152000}\geq0.
\]
Indeed, this makes $P_-/P_+$, and hence $\psi_+/\psi_-$,
nondecreasing. Since $\psi_\pm(1)=1$, it also gives
$\psi_+\leq\psi_-$.

We next apply Lemma~\ref{env:quotients} to these functions.
For $H=\psi_-^5$ and $J=T\psi_-/\psi_-^5$, it shows that
$\psi_-/K(\psi_-^5)$ is nonincreasing, because
$K(T\psi_-)=\psi_-$. Equivalently,
$\mathcal F(\psi_-)/\psi_-$ is nondecreasing. The same argument
with the opposite sign gives that
$\psi_+/\mathcal F(\psi_+)$ is nondecreasing. Finally,
$\mathcal F(\psi_+)/\mathcal F(\psi_-)$ is nondecreasing by
the same lemma. All three quotients
equal one at $1$, and therefore
\[
 \psi_+\leq\mathcal F(\psi_+)
 \leq\mathcal F(\psi_-)\leq\psi_-.
\]

Set $q_0:=\psi_-$ and $q_{n+1}:=\mathcal F(q_n)$. The preceding
quotient comparisons propagate through the iteration. In fact,
if $q_{n+1}/q_n$ is nondecreasing, so is
$q_{n+2}/q_{n+1}$. The lower comparison propagates because
\[
 \frac{\psi_+}{q_{n+1}}
 =\frac{\psi_+}{\mathcal F(\psi_+)}
  \frac{\mathcal F(\psi_+)}{\mathcal F(q_n)},
\]
and both factors are positive and nondecreasing whenever
$\psi_+/q_n$ is nondecreasing. Starting with $n=0$, induction
and normalization at $1$ yield
\[
 \psi_+\leq q_{n+1}\leq q_n\leq\psi_-\qquad\text{for }n\geq0.
\]
Thus $q_n$ decreases pointwise to a function $q_\infty$ between
$\psi_+$ and $\psi_-$. The logarithmic kernel bound allows us
to pass to the limit in $K(q_n^5)$ by dominated convergence.
Its value at $1$ stays positive because $q_n\geq\psi_+$.
Consequently $q_\infty=\mathcal F(q_\infty)$, and
\[
 Tq_\infty=\lambda q_\infty^5,\qquad
 \lambda:=\frac1{K(q_\infty^5)(1)}>0,\qquad
 q_\infty(0)=0,\quad q_\infty(1)=1.
\]
The same kernel bound gives continuity of $q_\infty$ on
$[0,1]$, and the equation gives smoothness away from $1$.
Each quotient $q_n/\psi_-$ is a product of the nondecreasing
positive quotients $q_{k+1}/q_k$, and this property passes to
the limit. Since $\psi_-'(t)>0$, differentiation on
$(0,1)$ gives
\[
 q_\infty'(t)\geq
 \frac{q_\infty(t)}{\psi_-(t)}\psi_-'(t)>0.
\]
To check smoothness at the remaining endpoint, integrate the
equation from $t$ to $1$ and use the vanishing flux. After the
change of variable $u=t+(1-t)v$, this gives
\[
 q_\infty'(t)=\frac1{1+t}\int_0^1
 (\lambda q_\infty^5-cq_\infty)\bigl(t+(1-t)v\bigr)\,dv.
\]
The right-hand side first gives a continuous derivative at $1$;
repeated differentiation then gives $q_\infty\in C^\infty([0,1])$.
Odd reflection across the regular point $t=0$ gives a smooth
solution on $[-1,1]$. Setting $A_0:=(\lambda/c)^{1/4}$, the
function $z\mapsto A_0q_\infty(1-2z)$ solves
\eqref{sym:geom-ode}, is positive before $z=1/2$, and has its
first zero there. The uniqueness result in 
\cite[Lemma~4.7]{NP} therefore gives $A_0=A$ and
$q_\infty=q$. We have proved
\[
 \psi_+(t)\leq q(t)\leq\psi_-(t)\qquad\text{for }0\leq t\leq1.
\]

It remains to extract the simpler bounds in the statement.
First, all three functions in the last display equal one at
$t=1$. Subtracting their common value, dividing by $t-1<0$,
and passing to the limit yields
$\psi_-'(1)\leq q'(1)\leq\psi_+'(1)$. The equation for $q$ at
$1$ and the definition of $\psi_\pm$ give
\[
 2q'(1)=c(A^4-1),\qquad
 \psi_\pm'(1)=1-\frac{P_\pm'(1)}{P_\pm(1)}.
\]
Substitution of the coefficients of $P_\pm$ now gives
\[
 \frac{103}{2}<\frac{659279}{12783}\leq A^4
 \leq\frac{3323723}{62571}<54.
\]

For the lower bound, we use concavity to bound
$P_+$ by its tangent at $1$. Since
$-P_+'(1)/P_+(1)=81054/20857<4$, we obtain
\[
 \frac{P_+(v)}{P_+(1)}
 \leq1+\frac{P_+'(1)}{P_+(1)}(v-1)
 \leq1+4(1-v)=5-4v.
\]
For the upper bound, concavity places $P_-$ above the chord
joining its endpoint values. Put
$k_0:=1-P_-(1)=7/9+17/57600$. Then
$P_-(v)\geq1-k_0v$. For each $v\in[0,1]$, the function
$k\mapsto(1-k)/(1-kv)$ is nonincreasing on $(0,1)$, since its
derivative is $(v-1)/(1-kv)^2$. Hence
\[
 \frac{P_-(1)}{P_-(v)}
 \leq\frac{1-k_0}{1-k_0v}
 \leq\frac{1-7/9}{1-7v/9}=\frac2{9-7v}.
\]
Taking $v=t^2$ in these inequalities gives
\[
 \frac{t^4}{(5-4t^2)^2}\leq\psi_+(t)^4
 \leq q(t)^4\leq\psi_-(t)^4
 \leq\frac{4t^4}{(9-7t^2)^2}.
\]
Multiplying by $A^4$ and using $103/2<A^4<54$ proves the
asserted estimates on the positive half. The identity
$w(1-z)=-w(z)$ proves them on the other half as well.
\end{proof}

\begin{remark}\label{rem:profile-construction}
The iteration in the preceding proof also provides a construction
of the  solution $w$ in \eqref{sym:geom-ode}, since it uses
only $T$ and the explicit comparison functions $\psi_\pm$.
Odd reflection of $q_\infty$, followed by the rescaling
$z\mapsto A_0q_\infty(1-2z)$, gives the required smooth solution.
The uniqueness result \cite[Lemma~4.7]{NP} is used only to
identify it with $w$ introduced in
Subsection~\ref{sec:geometry}.
\end{remark}

We can now estimate the eigenvalue $\Lambda_*$. For the lower bound,
we insert an explicit function in the variational quotient.
For the upper bound, we construct a positive function $g$ with
$L_{81}g>0$ and compare it with the positive eigenfunction
corresponding to $\Lambda_*$.

\begin{proof}[Proof of Proposition~\ref{prop:analytic-bounds}]
To obtain the lower bound, we look for polynomial test functions
supported on $[0,1]$, with greater weight near $t=1$, where the
potential is largest and $p$ vanishes. We consider sums of two
powers $t^m+bt^n$, with integers $1\leq m<n$ and $b>0$.
For each pair of exponents, the estimates below reduce the
desired inequality to an explicit quadratic inequality in $b$.
A convenient choice for which this inequality holds is $m=4$,
$n=16$ and $b=3$. More precisely, we set
$v(t)=t^4+3t^{16}$ on $[0,1]$ and $v(t)=0$ on $[-1,0)$.
It vanishes at the joining point and belongs to $\mathbf{H}$,
and its polynomial form makes all the moments explicit.
To show that its quotient in \eqref{np:vari} exceeds $64$, we need
\[
 5c\int_0^1 w((1-t)/2)^4v^2\,dt
 >\int_0^1\bigl[p|v'|^2+(c+64\rho)v^2\bigr]\,dt.
\]
We estimate the left-hand side from below using
Lemma~\ref{env:bounds}. To remove the rational denominator in
that bound, apply Cauchy--Schwarz to
$t^2v/(5-4t^2)$ and $t^{24}(5-4t^2)$. It gives
\[
 \int_0^1\frac{t^4v^2}{(5-4t^2)^2}\,dt
 \geq\frac{\left(\int_0^1t^{26}v\,dt\right)^2}
 {\int_0^1t^{48}(5-4t^2)^2\,dt}
 =\frac{(1/31+3/43)^2}{25/49-40/51+16/53}.
\]
Consequently,
\[
 5c\int_0^1 w((1-t)/2)^4v^2\,dt
 \geq\frac{15}{16}\frac{103}{2}
 \frac{(1/31+3/43)^2}{25/49-40/51+16/53}
 =\frac{118276495470}{6537174631}>\frac{452}{25}.
\]
For the right-hand side, expanding $v^2$ and $|v'|^2$
reduces the calculation to dealing with
\[
 I_n:=\int_0^1t^nv^2\,dt
 =\frac{1}{n+9}+\frac{6}{n+21}+\frac{9}{n+33},\qquad
 K_{ij}:=\int_0^1p(t)(t^i)'(t^j)'\,dt
 =\frac{2ij}{(i+j-1)(i+j+1)},
\]
where $n\geq0$ and $i,j\geq1$ are integers. We also use a
polynomial upper bound for $2\rho=1/(1+t)$. Indeed,
\[
 (1+t)\left(1-\frac34t+\frac14t^2\right)-1
 =\frac14t(1-t)^2\geq0\qquad\text{for }0\leq t\leq1.
\]
It follows that
\[
 \int_0^1\bigl[p|v'|^2+(c+64\rho)v^2\bigr]\,dt
 \leq K_{4,4}+6K_{4,16}+9K_{16,16}+cI_0+32(I_0-3I_1/4+I_2/4)
 =\frac{14412705313}{797986035}<\frac{452}{25}.
\]
The two strict inequalities prove $64<\Lambda_*$.  

For the upper bound, we seek $g>0$ with $L_{81}g>0$. The
regular endpoint behavior at $t=-1$ for the angular degree
nine suggests the factor $(1+t)^{9/2}$. We multiply it by a
positive correction using the denominator in the upper bound
of Lemma~\ref{env:bounds}. More precisely, set
\[
 b:=\frac79,\qquad j(t):=1-bt^2,\qquad
 h_0(t):=j(t)^{-2},\qquad g(t):=(1+t)^{9/2}h_0(t).
\]
The choice $h_0=j^{-2}$ makes both $h_0''/h_0$ and the bound
on the potential have denominator $j^2$, so their comparison
reduces to a polynomial inequality. To compute it, first note
that
\[
 -\bigl(p((1+t)^{9/2})'\bigr)'
 +81\rho(1+t)^{9/2}=\frac{99}{4}(1+t)^{9/2}.
\]
Expanding the derivatives in $L_{81}g$, and using
$2p\,((1+t)^{9/2})'/(1+t)^{9/2}+p'=9-11t$, gives
\[
 R(t):=-\frac{L_{81}g(t)}{g(t)}
 =p\frac{h_0''}{h_0}+(9-11t)\frac{h_0'}{h_0}
   +\mathcal U-\frac{99}{4},\qquad
 \frac{h_0'}{h_0}=\frac{4bt}{j},\quad
 \frac{h_0''}{h_0}=\frac{4b(1+5bt^2)}{j^2}.
\]
We must show that $R<0$. The functions $\mathcal U,h_0$ and
$p$ are even, and therefore
\[
 R(t)-R(-t)=18\frac{h_0'(t)}{h_0(t)}\geq0
 \qquad\text{for }0\leq t\leq1.
\]
It suffices to work on $[0,1]$. Inserting the upper bound from
Lemma~\ref{env:bounds} and multiplying by $1296j(t)^2$ gives
\[
 -1296j(t)^2R(t)
 \geq28287-36288t-17570t^2+28224t^3-2505t^4.
\]
To check positivity near $t=1$ as well as in the interior, write
$y=1-t$. The polynomial on the right becomes
\[
 148-3224y+52072y^2-18204y^3-2505y^4
 \geq148-3224y+31363y^2>0.
\]
The first inequality uses $0\leq y\leq1$. The last quadratic
is positive on the real line because its leading coefficient
is positive and $3224^2<4\cdot148\cdot31363$. Thus $R<0$ on
$[0,1]$, and the reflection comparison gives $R<0$ throughout
$(-1,1)$. Equivalently, $L_{81}g>0$.

Finally, let $v_*>0$ be the regular eigenfunction satisfying
$L_{\Lambda_*}v_*=0$. The endpoint estimates
\cite[p.~15, proof of Lemma~8.1 and the subsequent factorization]{NP} give
\[
 v_*(t)=O\bigl((1+t)^{\sqrt{\Lambda_*}/2}\bigr),\qquad
 v_*'(t)=O\bigl((1+t)^{\sqrt{\Lambda_*}/2-1}\bigr)
 \qquad\text{as }t\downarrow-1,
\]
while $v_*$ and $v_*'$ are bounded at $t=1$. Together with the
definition of $g$, these estimates show that
$p(gv_*'-g'v_*)$ tends to zero at both endpoints and that the
integrals below are finite. Multiplying $L_{81}g$ by $v_*$,
subtracting $gL_{\Lambda_*}v_*=0$, and integrating by parts
therefore yields
\[
 (81-\Lambda_*)\int_{-1}^1\rho(t)g(t)v_*(t)\,dt
 =\int_{-1}^1v_*(t)L_{81}g(t)\,dt>0.
\]
The integral multiplying $81-\Lambda_*$ is positive, so
$\Lambda_*<81$. This completes the proof.
\end{proof}

\end{document}